\documentclass[11pt]{article}
\usepackage{mathrsfs}
\usepackage{amsfonts}
\usepackage{authblk}
\usepackage{tikz}
\usetikzlibrary{positioning,arrows.meta}
\usepackage{makeidx}
\usepackage[leqno]{amsmath}
\usepackage{graphicx}
\usepackage{latexsym}
\usepackage{amsmath,amsfonts,amssymb,amsthm,mathrsfs,euscript,makeidx,color}
\usepackage{enumerate}

\allowdisplaybreaks[2]

\def\sqr#1#2{{\vcenter{\vbox{\hrule height.#2pt
				\hbox{\vrule width.#2pt height#1pt \kern#1pt \vrule width.#2pt}
				\hrule height.#2pt}}}}
\def\5n{\negthinspace \negthinspace \negthinspace \negthinspace \negthinspace }
\def\4n{\negthinspace \negthinspace \negthinspace \negthinspace }
\def\3n{\negthinspace \negthinspace \negthinspace }
\def\2n{\negthinspace \negthinspace }
\def\1n{\negthinspace }

\def\dbE{\mathbb{E}}
\def\dbF{\mathbb{F}}

\def\dbH{\mathbb{H}}

\def\dbP{\mathbb{P}}

\def\dbR{\mathbb{R}}
\def\dbS{\mathbb{S}}

\def\sD{\mathscr{D}}

\def\sL{\mathscr{L}}

\def\sS{\mathscr{S}}
\def\cF{\mathscr{T}}
\def\sU{\mathscr{U}}

\def\cF{{\cal F}}

\def\cM{{\cal M}}
\def\cN{{\cal N}}

\def\cU{{\cal U}}

\def\cX{{\cal X}}

\def\BS{{\bf S}}

\def\BU{{\bf U}}

\def\Im{{\mathop{\rm Im}\,}}
\def\Ker{\mbox{\rm Ker}}

\def\ds{\displaystyle}

\def\ss{\smallskip}
\def\ms{\medskip}

\def\q{\quad}
\def\qq{\qquad}
\def\hb{\hbox}

\def\({\Big (}
\def\){\Big )}

\def\lan{\langle}
\def\ran{\rangle}

\def\d{\delta}
\def\e{\varepsilon}

\def\si{\sigma}

\def\f{\varphi}

\def\i{\infty}

\def\Th{\Theta}

\def\O{\Omega}

\def\essinf{\mathop{\rm essinf}}

\def\cd{\cdot}

\def\bde{\begin{definition}\label}
\def\ede{\end{definition}}
\def\bel{\begin{equation}\label}
\def\ee{\end{equation}}
\def\bt{\begin{theorem}\label}
\def\et{\end{theorem}}
\def\bc{\begin{corollary}\label}
\def\ec{\end{corollary}}
\def\bl{\begin{lemma}\label}
\def\el{\end{lemma}}
\def\bp{\begin{proposition}\label}
\def\ep{\end{proposition}}
\def\bas{\begin{assumption}\label}
\def\eas{\end{assumption}}
\def\br{\begin{remark}\label}
\def\er{\end{remark}}
\def\bex{\begin{example}\label}
\def\ex{\end{example}}
\def\ba{\begin{array}}
\def\ea{\end{array}}
\def\ben{\begin{enumerate}}
\def\een{\end{enumerate}}

\def\square#1{\vbox{\hrule\hbox{\vrule height#1%
\kern#1\vrule}\hrule}}
\def\rectangle#1#2{\vbox{\hrule\hbox{\vrule height#1%
\kern#2\vrule}\hrule}}

\newtheorem{theorem}{\indent Theorem}[section]
\newtheorem{definition}[theorem]{\indent Definition}
\newtheorem{proposition}[theorem]{\indent Proposition}
\newtheorem{corollary}[theorem]{\indent Corollary}
\newtheorem{lemma}[theorem]{\indent Lemma}
\newtheorem{remark}[theorem]{\indent Remark}
\newtheorem{example}[theorem]{\indent Example}

\newtheorem{assumption}[theorem]{\indent Assumption}

\makeatletter

\@addtoreset{equation}{section}
\makeatother
	
\def\bea{\begin{equation*}}
\def\eea{\end{equation*}}
\def\bel{\begin{equation}\label}
\def\eel{\end{equation}}
\def\ba{\begin{array}}
\def\ea{\end{array}}

\def\({\Big (}
\def\){\Big )}

\def\q{\quad}
\def\qq{\qquad}

\def\d{\delta}
\def\e{\varepsilon}

\def\ms{\vspace{0.2cm}}
\def\ds{\displaystyle}

\begin{document}

\title{
A Unified Theory of Solvability for Stochastic Linear-Quadratic Control Problems II: The  Non-Homogeneous Cases}
\author{Hongwei Mei\thanks{ Department of Mathematics and Statistics, Texas Tech University, Lubbock, TX 79409, USA; Email: {\tt hongwei.mei@ttu.edu.} The author is partially supported by Simons Foundation's Travel Support for Mathematicians Program (No. 00002835).}}

\maketitle
\begin{abstract} In the existing theory of finite horizon stochastic linear-quadratic (LQ) optimal control problems, open-loop and closed-loop solvability are  not equivalent in general,  as demonstrated by explicit counterexamples. While they become equivalent  in standard infinite-horizon formulations with constant coefficients under suitable stabilizability and integrability assumptions. The work
\cite{Mei-2026} shows that the non-equivalence stems solely from the technical constraint on the $L^2$-integrability of the feedback strategy over the finite horizon in the earlier formulation. The main contribution of \cite{Mei-2026} lies in developing  a new framework of closed-loop solvability  for homogeneous cases, namely generalized closed-loop solvability, which removes such a technical  constraint.  Based on  
the aforementioned reference,
this paper is devoted to extending such a framework to   non-homogeneous cases, thereby completing the unified  theory  of  solvability for stochastic LQ problems in finite and infinite horizons.
\end{abstract}

\ms
		
		
		\ms
		
\section{Introduction}

Stochastic linear-quadratic (LQ) control provides a fundamental framework for studying optimal decision-making in dynamical systems subject to uncertainty. Its development builds on the classical works
of Kalman \cite{Kalman1960}, Wonham \cite{Wonham1968}, and Davis \cite{Davis1977}. Under suitable positive-definiteness assumptions, Riccati equations yield a unique optimal control in linear state-feedback form. The stochastic setting, however, permits solvability beyond
the classical assumptions. In particular, Chen, Li, and Zhou \cite{Chen-Li-Zhou1998} showed that stochastic LQ problems can admit optimal controls
with indefinite
and even negative definite
cost weights. This observation motivated extensive investigations of indefinite stochastic LQ control, including \cite{Lim-Zhou1999,Chen-Zhou2000,Chen-Yong2000}, as well as further studies of indefinite Riccati equations under various structural conditions \cite{Hu-Zhou2003,Qian-Zhou2013}.

Extensions of the classical Riccati approach have played an essential role in this 
direction.
Ait Rami, Moore, and Zhou \cite{Rami-Moore-Zhou2002} formulated a generalized Riccati equation using the Moore--Penrose pseudoinverse together with an algebraic compatibility condition. Related results were obtained in \cite{Wu-Zhou2001,Rami-Zhou-Moore2002};  see also
including applications to infinite-horizon problems and
infinite-horizon mean-field LQ control \cite{Huang-Li-Yong-2015,Sun-2017} and stochastic LQ problems with random coefficients \cite{Chen-Yong2000,Kohlmann-Tang-2003,Tang2003,Tang2015,Du2015,Lu-2020}. These developments illustrate both the flexibility of the LQ framework and the importance of the assumptions imposed on the coefficients, cost functional, and admissible feedback strategies.

Of particular relevance to the present work is the relationship between open-loop optimal controls and their closed-loop representations. For finite-horizon stochastic LQ problems, Sun, Li, and Yong \cite{Sun-Li-Yong-2016} established characterizations of open-loop and closed-loop solvability within the standard framework. Open-loop solvability is described through convexity and solvability of the associated optimality system, including the stationarity condition. Closed-loop solvability requires a regular solution of the differential Riccati equation and, in the nonhomogeneous setting, additional conditions on the associated backward stochastic differential equation and affine feedback term. Under this standard formulation, closed-loop solvability implies open-loop solvability, whereas the converse generally fails. For infinite-horizon problems, Sun and Yong \cite{Sun-Yong-2018} established equivalence under the assumptions of their framework. A systematic study on stochastic LQ control and differential games was
in \cite{Sun-Yong-2020}, while extensions involving regime switching can be found in \cite{Zhang-Li-Xiong2021,Mei-Wei-Yong-2024,
Mei-Wei-Yong-2025,Mei-Wang-Wei-Yong-2026}.

In contrast to
the standard formulation of closed-loop solvability that
requires  the  feedback strategies being
$L^2$-integrable over time,  \cite{Mei-2026} developed  a new framework, namely generalized closed-loop solvability, for the particular homogeneous stochastic LQ control problems. Under this new framework, \cite{Mei-2026} proves that  open-loop  and generalized closed-loop solvability  become equivalent. It is  also demonstrated that the previously established non-equivalence between open-loop and closed-loop solvability stems solely from a technical restriction in the earlier formulation of closed-loop solvability:  $L^2$-integrability of   closed-loop strategies.  Moreover, \cite{Mei-2026}  provided
a new insight to stochastic LQ control problems in that open-loop solvability is essentially equivalent to piecewisely local  closed-loop solvability. Based on this, the current paper is devoted to generalizing such a framework
to non-homogeneous cases, thereby completing the unified theory of solvability  for  stochastic LQ control problems in finite and infinite horizons. Different from \cite{Mei-2026} where the main focus lies in studying the well-posedness of the differential Riccati equation,
this paper focuses
on the backward stochastic differential equation corresponding to the non-homogeneous terms.

To motivate this investigation, we begin with an example illustrating how the standard square-integrability requirement on feedback strategies can prevent classical closed-loop solvability even when open-loop optimal controls exist. Such an example also explains why the idea adopted in  \cite{Mei-2026} for homogeneous cases can be extended to non-homogeneous cases.

\begin{example}\label{exaint}\rm
Consider a one-dimensional
controlled ordinary differential equation
(with control on $[0,2]$):
$$dX(t)=u(t)I(0<t<1)dt\text{ with } X(s)=x.$$
The control process $u(\cd)$ is taken from the set of all admissible control:
$$\sU[s,2]=\Big\{u(\cd):[s,2]\rightarrow \dbR~\Big|~\int_s^2 |u(t)|^2dt<\infty\Big\}.$$
Define the cost functional by
$$J_T (s,x ;u(\cd))=\int_s^1|(1-t) u(t)+X(t)+1|^2dt+\int_1^2|u(t)|^2dt+(X(2)+1)^2.$$

The open-loop solvability aims to find an optimal $\bar u(\cd)\in\sU[s,2]$ corresponding to the initial $X(s)=x$ such that
$$J_T (s,x ;\bar u(\cd))=\inf_{u(\cd)\in \sU[s,2]}J_T (s,x;u(\cd)).$$
While the closed-solvability aims to find a uniform $\Th(\cd)\in L^2[0,2]$ and $v(\cd)\in L^2[0,2]$
such that
$$J_T (s,x ; u^{\Th,v}(\cd))=\inf_{u(\cd)\in \sU[s,T]}J_T (s,x ;u(\cd))\text{ for all }X(s)=x,$$
where $u^{\Th,v}(\cd)$ denotes the realized control using the feedback control $u(\cd)=\Th(\cd)X(\cd)+v(\cd)$.

Under this framework, it is standard
that the above problem is uniquely open-loop solvable. More specifically, for any $(s,\xi )\in[0,1)\times\dbR,$ $$\bar u(t)=\begin{cases}-\frac {x+1}{1-s},\q t\in(s,1);\\0,\q t\in(1,2);\end{cases}\text{ with }\int_s^2|\bar u(t)|^2dt=\frac {(x+1)^2}{1-s}<\infty,$$
is the unique optimal control admitting
$$\bar u(t)=\begin{cases}-\frac 1{1-t} \bar X(t)-\frac{1}{1-t},\q t\in(s,1);\\
0\cdot \bar X(t),\q t\in(1,2).\end{cases}.$$
The value function is
$$V_T(s,\xi )=\begin{cases}&0,~s\in[0,1),\\&(x+1)^2, ~s\in[1,2].\end{cases}$$

While the above problem is not closed-loop solvable
 because  $$ \int_s^1(1-t)^{-2}dt=\infty.$$
 Hence the above problem is not closed-loop solvable. This example justifies the non-equivalence among closed-loop and open-loop solvability for stochastic LQ problems in a finite-horizon.
\end{example}

 Even though the above problem fails to be closed-loop solvable,  we
  note that the open-loop optimal controls indeed can be realized by  a uniform feedback control
  $u(t)=\Th(t) X(t)+V_T(t)$.  The failure  arises from the non $L^2$-integrability of the feedback  strategy only. Therefore, it is natural to ask whether we can remove such a constraint in the previous formulation of closed-loop solvability so that the open-loop solvability and the revised
  formulation of closed-loop solvability are
  equivalent. An effort on this direction, termed  ``weak closed-loop solvability"
  can be found in
  in \cite{Sun-Wang-Yong-2019} and subsequently considered in
  \cite{Wen-Li-Xiong-2021,Sun-Wang-2021,Li-Wang-Xiong-Zhang-2025}.
  As pointed in \cite{Mei-2026}, there exist limitations in the formulation ``weak closed-loop solvability" as it requires the closed-loop strategy is locally $L^2$-integrable except terminal time only, justified by a concrete counterexample  in  \cite{Mei-2026} or Example \ref{exaint} in the current paper.  Instead, \cite{Mei-2026} provided a different formulation termed as  ``generalized closed-loop solvability" for homogeneous cases
  to remove the technical assumption. Based on this, \cite{Mei-2026} justified the equivalence between open-loop solvability and generalized  closed-loop solvability. This paper develops further
  the parallel results for complex non-homogeneous problems to complete
  the unified theory on solvability for stochastic LQ control problems. To work with non-homogeneous problems,  it is necessary
   to work with a more complex framework of stochastic LQ control problem  compared to \cite{Mei-2026, Sun-Li-Yong-2016} so that the non-homogeneous problem enables the treatment of
   random initial data and the cost functional using
   a conditional expectation. The main reason for this is to guarantee the validity of the Bellman principle, which plays an essential role in our proof  in what follows.

 The rest of this paper is arranged as follows. We formulate our main non-homogeneous  problem in Section \ref{sec:for}. To begin,
 we recall some important results  on the classical theory of solvability and the new developments in \cite{Mei-2026} for homogeneous case. Then the new framework on generalized closed-loop solvability is introduced in Section \ref{sec:gcl}. Section \ref{sec:rp} introduces some regularized problems, which play pivot role in achieving our main results. Then  the equivalence between open-loop and closed-loop solvability is proven in Section \ref{sec:mr}. In Section \ref{sec:IP}, we apply the new framework on infinite-horizon stochastic LQ control problems. This reveals the essence why closed-loop and open-loop solvability are equivalent for infinite-horizon problems.  Finally, some concluding remarks are made in Section \ref{sec:cr}.
 
  This paper is written for the celebration of Professor Jiongmin Yong's 70th birthday. He is  a tireless mentor, great collaborator, and a dear friend. At this special occasion,  we send him our best wishes.

\section{Formulation}\label{sec:for}
Let  $(\Omega,\cF,\dbP)$ be a complete probability
space, on which   there exists a standard Brownian motion $\{W(t):t\geq 0\}$. Denote by $\dbF=\{\cF_t:t\geq 0\}$, the augmentation of the natural filtration of the Brownian motion with all  $\dbP$-null sets. Write
$$\dbE_s[\cd]=\dbE[\cd|\cF_s].$$
We assume that $\cF_0$ is  trivial. Hence $\dbE_0[\cd]=\dbE[\cd].$

For an $A\in\dbR^{n\times m}$, denote by $A^\top$
its transpose.
Let  $\dbS^k$ denote the set of $k$-dimensional symmetric matrices, 
 $S^k_{\geq 0}$ (resp. $S^k_{>0}$) denote
the   $k$-dimensional symmetric non-negative definite (resp., positive-definite) matrices.
For $M\in\dbS^n_{\geq 0}$, let its orthogonal decomposition be
 $$M=U^\top \text{diag}(\lambda_1,\cdots,\lambda_k,0,\cdots,0)U,$$ with $U^\top U=I$ and $\lambda_i>0$.
 Define  $$M^\dagger:=U^\top \text{diag}(\lambda_1^{-1},\cdots,\lambda_k^{-1},0,\cdots,0)U\in \dbS^n_{\geq 0},$$
 The $M^\dagger$ is said to be
 the {\it Moore-Penrose Pseudoinverse} of $M$. Because  we only consider an  inverse for non-negative definite symmetric matrices, such an easier version is adopted here only.
 Note that
$$M^\dagger M M=MM^\dagger M=MMM^\dagger=M.$$

The following notations are adopted throughout this paper.
\begin{align*}&\Im[H]:=\{Hx:x\in\dbR^m\},~\Ker[H]:=\{x\in\dbR^m:Hx=0\}\text{ for } H\in\dbR^{n\times m},\\
&L^2_\cF(\dbR^k):=\Big\{\f:\O\to\dbR^k\Big|\f(\cd)\hb{ is $\cF$-measurable with }\dbE|\f|^2<\infty\Big\},\\
&L^0(s,T;\dbH):=\Big\{\f:[s,T]\to\dbH\Big|\f(\cd)\hb{ is measurable} \Big\},\\
&L_\dbF^0(s,T;\dbH):=\Big\{\f:[s,T]\times\Omega\to\dbH\Big|\f(\cd)\hb{ is $\dbF$-adapted} \Big\},\\
&L^p_\dbF(s,T;\dbR^k):=\Big\{\f:[s,T]\times\O\to\dbR^k\Big|\f(\cd)\hb{ is $\dbF$-adapted with }\dbE\int_s^T|\f(s)|^pds<\i\Big\},\\
&\sL^p_\dbF(s,T;\dbR^k):=\Big\{\f:[s,T]\times\O\to\dbR^k\Big|\f(\cd)\hb{ is $\dbF$-adapted with }\dbE_s\int_s^T|\f(s)|^pds<\i,\text{ a.s.}\Big\},\\
&S^2_{\mathbb{F}}(s,T;\mathbb{R}^k)=
\Big\{
\varphi:[s,T]\times\Omega\to\mathbb{R}^k\Big|\\
&\qq\qq
\varphi(\cdot)\ \text{is }\mathbb{F}\text{-adapted   with continuous paths and }
\dbE\Big[
\sup_{s\le t\le T}|\varphi(t)|^2
\Big]<\infty,
\Big\},
\\
&\sS^2_{\mathbb{F}}(s,T;\mathbb{R}^k)=
\Big\{
\varphi:[s,T]\times\Omega\to\mathbb{R}^k\Big|\\
&\qq\qq
\varphi(\cdot)\ \text{is }\mathbb{F}\text{-adapted   with continuous paths and }
\dbE_s\Big[
\sup_{s\le t\le T}|\varphi(t)|^2
\Big]<\infty,\text{ a.s.}
\Big\},
\\
&AC(s,T;\dbS^k):=\Big\{\f:[s,T]\to\dbS^k\Big|\f(\cd)\hb{ is absolute continuous}\Big\}.
\end{align*}
Throughout this paper, the following is always assumed:
\begin{align*}&
A(\cd),\in L^1(0,T;\dbR^{n\times n}), ~B(\cd),\in L^2(0,T;\dbR^{n\times m}),\\
&C(\cd)\in L^2(0,T;\dbR^{n\times n}),  ~D(\cd)\in L^\infty(0,T;\dbR^{n\times m}),\\
 &Q(\cd)\in L^1(0,T;\dbS^{n}),~ R(\cd)\in L^\infty(0,T;\dbS^{m}),~  S(\cd)\in L^2(0,T;\dbR^{m\times n}),~G\in\dbS^n,\\
 & b(\cd)\in L_\dbF^1(0,T;\dbR^n),~\si(\cd)\in L_\dbF^2(0,T;\dbR^n),\\
 & q(\cd)\in L_\dbF^1(0,T;\dbR^n),~r(\cd)\in L_\dbF^2(0,T;\dbR^m),~g\in L^2_{\cF_T}(\dbR^n).
 \end{align*}

Consider the following $n$-dimensional homogeneous controlled  stochastic differential equation (SDE):
\begin{align}\label{31SDE4-1}\begin{cases}  &dX(t)\!=\![A(t)X(t)\! +\! B(t)u(t)  \!+\!b(t)]dt\!+\![C(t)X(t) \! +\! D(t)u(t)\! +\!\sigma(t)]dW(t),~t\in[s,T], \\
 &X(s)=\xi.\end{cases}\end{align}
The  cost functional is defined by
 \begin{align}\label{31cost4-1}
  & J_T(s,\xi;u(\cd))
   =\dbE_s\Big[\int_s^Tf(t,X(t),u(t))dt+\lan GX(T)+2g, X(T)\ran\Big],
\end{align}
where
$$f(t,x,u)=\lan Q(t)x,x\ran +2\lan S(t)x,u\ran+\lan R(t)u,u\ran +2\lan q(t),x\ran+2\lan r(t),u\ran.$$

The $n$-dimensional solution process $X(\cd)$ is  referred to as the {\it  state process}  and  the $m$-dimensional stochastic process $u(\cd)$ is
termed the  {\it control process}. Write by {\it the set of all possible initial data} and  {\it the set of admissible controls}
\begin{align*}&\sD:=\Big\{(s,\xi):s\in[0,T], \xi\in L^2_{\cF_s}(\dbR^n)\Big\},~~\sU[s,T]:=\sL^2_\dbF(s,T;\dbR^m).
\end{align*}

For any $u(\cdot)\in \sU[s,T]$ and $(s,  \xi)\in\sD$,  \eqref{31SDE4-1} admits a unique solution written by
$$X (\cd;s, \xi; u(\cd))\in \sS^2_\dbF(s,T;\dbR^n).$$
Consequently, the cost functional  $J_{T}(s,\xi ;u(\cd))$ is well-defined. This allows us to consider the following optimal control problem.\ms

\noindent {\bf Problem (LQ)$_{T}$:} for any $(s, \xi)\in\sD$, find a $\bar u(\cd)\in \sU[s,T]$ such that
\begin{equation*}
J_{T}(s, \xi;\bar u(\cd))=\essinf_{u(\cd)\in \sU[s,T]}J_{T}(s, \xi; u(\cd))=:V_T(s, \xi).
\end{equation*}
Here $V_T(\cd)$ is called the {\it value function} for Problem (LQ)$ _{T}$. \ms

Problem (LQ)$_{T}$ is usually referred to as a {\it  stochastic LQ control problem in a finite-horizon.}
Different from \cite{Sun-Yong-2020}, we allow  random initials and therefore  the cost functional is defined as a conditional expectation on $\cF_s$.

Let us consider the homogeneous case for Problem (LQ)$_{T}$.
  For the particular case when  $b,\sigma,q,r$ are all 0, write
$$J^0_{T}(s, \xi; u(\cd)):=J_{T}(s, \xi; u(\cd)).$$
We consider the following parallel optimal control problem.\ms

\noindent {\bf Problem (LQ)$^0_{T}$:}
For any $(s, \xi)\in\sD$, find a $\bar u(\cd)\in \sU[s,T]$ such that
\begin{equation*}
J^0_{T}(s, \xi;\bar u(\cd))=\essinf_{u(\cd)\in \sU[s,T]}J^0_{T}(s, \xi; u(\cd))=:V^0_T(s, \xi).
\end{equation*}
Here $V^0_T(\cd)$ is called the {\it value function} for Problem (LQ)$^0_{T}$. \ms

The new framework for Problem (LQ)$^0_{T}$ has been extensively studied in \cite{Mei-2026}. In this paper, we are focused on Problem (LQ)$_{T}$. We need the following parallel definitions for  Problem (LQ)$_{T}$.

\begin{definition}[Finiteness] \rm Problem (LQ)$_{T}$ is called {\it finite at $(s, \xi)\in\sD$} if $$V_T(s, \xi)>-\infty,\text{ a.s.}.$$
Problem (LQ)$_{T}$ is called {\it finite} if it is finite at all $(s, \xi)\in\sD.$
\end{definition}

\begin{definition}[Open-Loop Solvability]\label{31defopn} \rm Problem (LQ)$_{T}$ is called {\it open-loop solvable at $(s, \xi)\in\sD$} if there exists a $\bar u(\cd)\in \sU[s,T]$ (depending on $(s, \xi)$) such that
$$ J_{T}(s, \xi;\bar u(\cd))=V_T(s, \xi)>-\infty,\text{ a.s.}.$$ Problem (LQ)$_{T}$ is called {\it open-loop solvable} if it is open-loop solvable at all $(s, \xi)\in\sD$.
\end{definition}

\begin{definition}[$L^2$-Closed-Loop Strategy]\rm  A couple $(\Th(\cd),v(\cd))\in L^0(0,T;\dbR^{m\times n})\times L^0_\dbF(0,T;\dbR^{ n})$ is called an {\it $L^2$-closed-loop strategy} if $\Th(\cd)\in L^2(0,T;\dbR^{m\times n })$ and $v(\cd)\in L_\dbF^2(0,T;\dbR^{m })$.
Use $\BU[0,T]$ to denote the set of all possible $L^2$-closed-loop strategies.
\end{definition}

 For any $(\Th(\cd),v(\cd))\in\BU[0,T]$,
 the realized control process
$u^{\Th,v}(\cd)$ uses
the feedback control $u(t)=\Th(t)X(t)+V_T(t)$ in \eqref{31SDE4-1}. For any given $(s,\xi)\in\sD,$ it  follows that
$$u^{\Th,v}(\cd)\in L_\dbF^2(s,T;\dbR^m)\subset\sU[s,T].$$
We are now in a position
to define  closed-loop solvability.

\begin{definition}[Closed-Loop Solvability]\rm Problem (LQ)$_{T}$ is called {\it closed-loop solvable} if there exists a uniform  $(\Th(\cd),v(\cd))\in\BU[0,T]$ such that
$$V_T(s, \xi)=J_T(s,\xi;u^{\Th,v}(\cd))\text{ for all }(s,\xi)\in\sD.$$
\end{definition}

It has been proven that the closed-loop solvability can be equivalently characterized as the well-posedness of associated differential Riccati  equation (DRE) and backward stochastic differential equation (BSDE) in \cite{Sun-Li-Yong-2016}.

\begin{definition}[Well-posedness of DRE]\rm Consider the following DRE on $[0,T]$,
\begin{align}\label{DRE}\begin{cases}
&\dot P+A^\top P+PA+C^\top P C+Q\\
&\qq- (B^\top P+D^\top PC +S)^\top(R+D^\top PD)^\dagger (B^\top P+D^\top PC +S) =0,
\\
& P(T)=G,\\
& R+D^\top P D\geq 0,~ \Im[B^\top P+D^\top PC +S]\subset \Im[R+D^\top P D],~ \text{a.s.-}dt.\end{cases}
\end{align}

(1). $P(\cd)\in AC(0,T;\dbS^n)$ is called a {\it strongly regular solution} if there exists a $\d>0$ such that
$$R+D^\top P D\geq \d I, \text{ a.s.-}dt.$$
In this case,  $(R+D^\top PD)^\dagger=(R+D^\top PD)^{-1}$.\ss

(2). $P(\cd)\in AC(0,T;\dbS^n)$ is called a {\it regular solution} if
$$(B^\top P+D^\top PC +S)^\top(R+D^\top PD)^\dagger (B^\top P+D^\top PC +S)\in L^1(0,T;\dbR^{m\times n}).$$

(3). $P(\cd)\in AC(0,T;\dbS^n)$ is called a {\it $L^2$-regular solution} if
$$\Th^\circ(\cd):=-(R+D^\top PD)^\dagger (B^\top P+D^\top PC +S)\in L^2(0,T;\dbR^{m\times n}).$$
\end{definition}

By the assumption on the coefficients adopted in the paper, we can see that
$$\text{strongly regular solution}\Longrightarrow\text{$L^2$-regular solution}\Longrightarrow\text{regular solution}.$$

\begin{definition}[Well-posedness of BSDE] \rm Consider the following BSDE on $[0,T]$,
\begin{align}\label{BSDE1}\begin{cases} &d\eta=\zeta dW-(A^\top \eta+C^\top\zeta + Pb+q)dt\\
&\qq+(B^\top P+D^\top PC +S)^\top(R+D^\top P D)^\dagger(B^\top\eta+D^\top\zeta +D^\top P\sigma+r)dt,\\
&\eta(T)=g.
\end{cases}
\end{align}

(1).
A couple $$(\eta(\cd),\zeta (\cd))\in S_\dbF^2(0,T;\dbR^n)\times L_\dbF^2(0,T;\dbR^n)$$ is called a {\it regular solution}
if
\begin{align*}\begin{cases}&B^\top\eta+D^\top\zeta +D^\top P\sigma+r\in\Im[R+D^\top P D],\text{ a.s.-}dt\times d\dbP,\\
&(B^\top P+D^\top PC +S)^\top(R+D^\top P D)^\dagger(B^\top\eta+D^\top\zeta +D^\top P\sigma+r)\in L^1_\dbF(0,T;\dbR^n).\end{cases}\end{align*}

(2). A couple $$(\eta(\cd),\zeta (\cd))\in S_\dbF^2(0,T;\dbR^n)\times L_\dbF^2(0,T;\dbR^n)$$ is called a {\it $L^2$-regular solution}
if
\begin{align*}\begin{cases}&B^\top\eta+D^\top\zeta +D^\top P\sigma+r\in\Im[R+D^\top P D],\text{ a.s.-}dt\times d\dbP,\\
&v^\circ(\cd)=-(R+D^\top P D)^\dagger(B^\top\eta+D^\top\zeta +D^\top P\sigma+r)\in \sU[0,T].\end{cases}\end{align*}\end{definition}

In fact,
for BSDE, the following assertion holds:
$$\text{$L^2$-regular solution}\Longrightarrow\text{regular solution}.$$
The following uniform convexity is also commonly adopted in  literature as well.

\begin{definition}[Uniform Convexity] \rm The cost functional  is called {\it uniform convex}  if there exists a $\d>0$ such that for any $s\in[0,T]$,
$$J^0_T(s,0;u(\cd))\geq \d\dbE\Big[\int_s^T|u(t)|^2dt\Big|\cF_s\Big]\text{ for all }u(\cd)\in\sU[s,T].$$

\end{definition}

With all the
definitions above, let us present the closed-loop solvability obtained in the literature. 
Similar results for the formulation with deterministic initial data
can be  found
in\cite{Sun-Li-Yong-2016}. To make
the paper contained,
we will prove the following theorem in Appendix \ref{appendixa}.

\begin{theorem} \label{thm1}

{\rm (1).}
If Problem (LQ) is finite, the Bellman principle holds, i.e.,
$$V_T(s,\xi)=\essinf_{u(\cd)\in\sU[s,t]}
\dbE_s\Big[\int_s^t f(r,X,u)dr+V_T(t,X(t))\Big].$$

{\rm (2).}
If Problem (LQ)$_T^0$ is finite, the value function can be represented as   $$V_T^0(s,\xi)=\lan \bar P(s)\xi,\xi\ran.$$
where $\bar P(\cd):[0,T]\rightarrow \dbS^n$ is bounded and is right-continuous with left-limit.\ss

{\rm (3).} If Problem (LQ)$_T$ is solvable, Problem (LQ)$_T^0$ is solvable.
Let $\bar u(\cd)\in\sU[s,T]$ be any optimal control for Problem (LQ)$_T$. Consider the following optimal forward-backward systems
\begin{align}\label{optimalXYu}
\begin{cases}
&d \bar X=[A \bar X + B \bar u  +b]dt+[C \bar X  + D\bar u +\sigma]dW,\\
&d \bar Y=-\big[  A^\top  \bar Y+C^\top\bar  Z+Q \bar X+S^\top \bar u+q\big]dt+\bar ZdW,\\
& \bar X(s)=\xi,~ \bar Y(T)=G \bar X(T)+g,\\
&B^\top \bar  Y+D^\top  \bar Z+S \bar X+R\bar u+r=0,\text{ a.s.-}dt\times d\dbP.
\end{cases}
\end{align}
Then
$$ \bar\eta:=\bar Y- \bar P  \bar X$$
is independent of the choice of $\bar u(\cd)$ and $(s,\xi)\in\sD$. Moreover, the value function can be represented as
$$V_T(s,\xi)=\lan\bar P(s)\xi,\xi\ran+2\lan\bar\eta(s),\xi\ran+V_T(s,0).$$

{\rm (4).} Problem (LQ)$_{T}$ is closed-loop solvable if and only if  DRE \eqref{DRE} admits an $L^2$-regular solution and BSDE \eqref{BSDE1} admits a $L^2$-regular solution. In this case, $(\Th(\cd),v(\cd))\in\BU[0,T]$ is an optimal  $L^2$-closed-loop strategy   if and only if $$\Th(\cd)=\Th^\circ(\cd)+\Phi(\cd),~~v(\cd)=v^\circ(\cd)+\phi(\cd),$$ for some $(\Phi,\phi)\in\BU[0,T]$ with
$$(R+D^\top P D)\Phi=0,~(R+D^\top P D)\phi=0\text{ a.s.-}dt.$$

{\rm (5).} If the uniform convexity condition holds, DRE \eqref{DRE} admits  a strongly  regular solution and  \eqref{BSDE1} admits a $L^2$-regular solution.  In this case, Problem (LQ)$_{T}$ is  closed-loop solvable and $(\Th^\circ(\cd), v^\circ(\cd))\in\BU[0,T]$ is the unique optimal $L^2$-closed-loop strategy.

\end{theorem}

\section{Generalized Closed-Loop Solvability}\label{sec:gcl}

Similar to \cite{Mei-2026},   we will develop a new framework, namely {\it generalized closed-loop solvability}, to fill the gap between open-loop and closed-loop solvability for non-homogeneous Problem (LQ)$_T$.
We begin with the following
definition.

\begin{definition}[Admissible Closed-Loop Strategy]\label{defacL} \rm
A couple $(\Th(\cd),v(\cd))\in L^0(0,T;\dbR^{m\times n})\times L^0_\dbF(0,T;\dbR^m)$ is called  an {\it admissible closed-loop strategy} if for any $(s, \xi)\in\sD$, there exists a control process $ u(\cd)\in \sU[s,T]$ such that
$$ u(\cd)=\Th(\cd)X(\cd;s, \xi; u(\cd))+v(\cd)\text{ in } \sU[s,T].$$
Write $\BU^{ad}[0,T]$ by the set of all admissible  feedback strategies. We emphasize that $(\Th(\cd),v(\cd))$ is independent of $(s,\xi )\in\sD$.
\end{definition}

Compared  with  $L^2$-closed-loop strategies,   the new definition ensures  the $L^2$-integrability of $\Th(\cd)X(\cd;s, \xi; u(\cd))+v(\cd)$ as a whole for any $(s,\xi)\in\sD$.   It can be seen
that the feedback strategy $\Th(t)=-(1-t)^{-1}$ and $V_T(t)=-(1-t)^{-1}$ in the example presented in the introduction belongs to such a case. The above definition generalizes the notation of $u^{\Th,v}(\cd)$ for $(\Th(\cd),v(\cd))\in \BU^{ad}[0,T]$ as a closed-loop strategy with  $$\BU[0,T]\subsetneq \BU^{ad}[0,T].$$ The following is the result.

\begin{proposition}\label{proposition Thlocal} Suppose $(\Th(\cd),v(\cd))\in \BU^{ad}[0,T]$ is an admissible closed-loop strategy. Then at any $(s,\xi)\in \sD,$ the following SDE admits a unique solution $X(\cd)\in S_\dbF^2(s,T;\dbR^n)$: \begin{align}\label{feedbackSDE}\begin{cases}  &dX=[(A+B\Th )X+B v+b]dt+[(C+D\Th)X+D v+\sigma]dW,~t\in[s,T], \\
 &X(s)=\xi.\end{cases}\end{align}
\end{proposition}

\begin{proof} The existence holds trivially from the definition of a generalized closed-loop strategy. We need only
prove the uniqueness.

Suppose at $(s,\xi ),$ there exist $u_1(\cd)$ and $u_2(\cd)$ (with corresponding solution $X_1(\cd)$ and $X_2(\cd)$) such that
$$u_i(\cd)=\Th(\cd)X_i(\cd)+v(\cd)\in \sU[s,T].$$
Then it can be easily seen that
$$u_1(\cd)-u_2(\cd)=\Th(\cd)(X_1(\cd)-X_2(\cd))\in \sU[s,T].$$
Note that $X_1(\cd)-X_2(\cd)$ is the solution
$$d(X_1-X_2)=[A(X_1-X_2)+B(u_1-u_2) ]dt+[C(X_1-X_2)+D(u_1-u_2) ]dW.$$
By the uniqueness of the solution for homogeneous cases (see \cite[Proposition 3.2]{Mei-2026}),
$X_1(\cd)=X_2(\cd)$. The proof is complete.
\end{proof}

Now we are ready to define the generalized closed-loop solvability.

\begin{definition}[Generalized Closed-Loop Solvability]\rm
  Problem (LQ)$_T $ is called {\it generalized closed-loop solvable} if  there exists a uniform $(\Th,v)\in \BU^{ad}[0,T]$ such that
$$V_T(s, \xi)=J_T(s,\xi;u^{\Th,v
}(\cd))\text{ for all }(s,\xi)\in\sD.$$

\end{definition}

Provided that $\BU[0,T]\subset \BU^{ad}[0,T]$, if the optimal admissible closed-loop strategy $(\Th(\cd),v(\cd))$ belongs to $\BU[0,T]$, then the generalized closed-loop solvability refines to closed-loop solvability. This explains why our result here is a generalization for that in \cite{Sun-Li-Yong-2016}. Now let us present  the main result of this paper.

 \begin{theorem}\label{31thmclosedloopsolv}
{\rm(1).}  Problem (LQ)$_T $ is generalized closed-loop solvable if and only if it is open-loop solvable. In this scenario, there exists an optimal admissible closed-loop strategy $(\bar \Th^*(\cd),\bar v^*(\cd))\in\BU^{ad}[0,T]$ such that $u^{\bar \Th^*,\bar v^*}(\cd)$ is an optimal open-loop control at any $(s,\xi )$ satisfying
$$\dbE_s\int_s^T|u^{\bar \Th^*,\bar v^*}(t)|^2dt\leq \dbE_s\int_s^T| \bar u(t)|^2dt<\infty$$
for any  optimal open-loop control $\bar u(\cd)\in\sU[s,T]$ at $(s,\xi)\in\sD,$ i.e., $u^{\bar \Th^*,\bar v^*}(\cd)$ is the optimal open-loop control  with the minimal conditional $L^2$-norm at any $(s,\xi )\in\sD$.\ss

{\rm(2).}  If Problem (LQ)$_T $ is open-loop solvable, there exists
(at most) a countable decomposition  $\{[t_k,s_k)\}$ of $[0,T)$ such that $\bar \Th^*(\cd)$ and $\bar v^*(\cd)$ are locally $L^2$-integrable on $[t_k,s_k)$ for all $k,$ i.e.,
$$\int_{t_k}^{s_k-\e}|\bar \Th^*(t)|^2dt+\dbE\int_{t_k}^{s_k-\e}|\bar v^*(t)|^2dt
<\infty\text{ for each }\e\in (0,s_k-t_k).$$

{\rm(3).} If Problem (LQ)$_T $ is open-loop solvable,  on each $[t_{k},s_k)$, for any $\e\in (0,s_k-t_k),$  there exists a unique $L^2$-regular solution tuple $(P(\cd), \eta(\cd),\xi(\cd))\in  AC(t_k,s_k-\e;\dbS^n)\times S_\dbF^2(t_k,s_k-\e;\dbR^n)\times L_\dbF^2(t_k,s_k-\e;\dbR^n)$  to the following forward-backward system
\begin{align}\label{DREk}\begin{cases}
&\dot{P}+A^\top P+PA+C^\top  P C+Q\\
&\q- (B^\top  P+D^\top PC +S)^\top(R+D^\top  PD)^\dagger (B^\top  P+D^\top  PC +S) =0,
\\
&d\eta=\xi dW-(A^\top \eta+C^\top \xi+  Pb+q)dt\\
&\qq+(B^\top  P+D^\top  PC +S)^\top(R+D^\top  P D)^\dagger(B^\top \eta+D^\top \xi+D^\top  P\sigma+r)dt,\\
&R+D^\top P D\geq 0, ~\text{a.s.-}dt,\\
&B^\top\eta+D^\top\xi+D^\top P\sigma+r\in\Im[R+D^\top P D],\text{ a.s.-}dt\times d\dbP,\\
&  \Im[B^\top P+D^\top PC +S]\subset \Im[R+D^\top P D],~ \text{a.s.-}dt,\\&
P(s_k-\e)=\bar P(s_k-\e),~\eta(s_k-\e)=\bar \eta(s_k-\e).\end{cases}
\end{align}
 For each $s\in[0,T]$,  $P(s)=\bar P(s)$ and $\eta(s)=\bar \eta(s)$ where $\bar P $ and $\bar\eta$ are defined in Theorem \ref{thm1}.  Moreover, the optimal admissible closed-loop strategy admits the following representation
\begin{align*}\begin{cases}&\bar\Th^*(\cd)=\bar \Th^\circ(\cd)+\bar \Phi^*(\cd)\in L^2(t_k,s_k-\e;\dbR^{m\times n}),\\
&\bar v^*(\cd)=\bar v^\circ(\cd)+\bar \phi^*(\cd)\in L^2_\dbF(t_k,s_k-\e;\dbR^m),\end{cases}\end{align*}
for some $\bar\Phi^*(\cd)\in L^2(t_k,s_k-\e;\dbR^{m\times n})$ and $\bar \phi^*(\cd)\in L^2_\dbF(t_k,s_k-\e;\dbR^m)$ satisfying
$$(R+D^\top \bar P D)\bar \Phi^*=0,~(R+D^\top\bar P D)\bar \phi^*=0,\text{ a.s.-}dt\times d\dbP.$$

{\rm (4).} At any $(s,\xi)\in\sD$ with $s<s_k$,
\begin{align}& \dbE_s V_T(s_k^-,\bar X^*(s_k))= \dbE_sV_T(s_k,\bar X^*(s_k)),\text{ and }\label{singularcost}\\
&\partial_\xi V_T(s_k,\bar X^*(s_k))=\partial_\xi V_T(s_k^-,\bar X^*(s_k)).\label{singularopt}\end{align}

\end{theorem}

\begin{remark}\rm
Some explanation is in order.

In (2), we provide a new characterization for open-loop solvability. When the problem is merely open-loop solvable, there exists a sequence of singular times where the $L^2$-norm of the optimal admissible closed-loop strategy explodes. At those singular times,  the value function can be  discontinuous. While during the time horizon between two singularities, Problem (LQ)$_T$ is admits  optimal $L^2$-closed-loop  strategies. This essentially indicates
that   Problem (LQ)$_T$ is  piecewisely locally closed-loop solvable.

 Indeed, (3)  can provide an
informal justification of  the optimality of $(\bar\Th^*(\cd),\bar v^*(\cd))$ through the application of It\^o's formula. For simplicity, we assume the terminal time $T$ is the only singular time.
Let $X$ be the solution process at $(s,\xi )\in \sD $ under   $u(\cd)\in\sU[s,T]$.
Applying It\^o's formula on $\lan P(t)X(t), X(t)\ran+2\lan \bar\eta(t), X(t)\ran$ on $[s,T-\e]$, steady calculation yields that
\begin{align*}
 &\dbE_s\int_s^{T-\e}f(t,X,u)dt=\lan\bar P(s)\xi,\xi\ran+2\lan \bar\eta(s), \xi\ran\\
&\qq -\dbE_s\int_s^{T-\e}\Big(\lan\bar P\sigma,\sigma\ran+2\lan\bar\eta,b\ran+2\lan\zeta,\sigma\ran-\lan (R+D^\top P D)\bar v^*,\bar v^*\ran\Big)dt\\
&\qq+\dbE\int_s^{T-\e}|u-\bar \Th^* X-\bar v^*|^2dt-\dbE\lan [P(T-\e)+2\bar\eta(T)]X(T), X(T)\ran\\
&=\lan\bar P\xi,\xi\ran+2\lan \bar\eta(s), \xi\ran+V_T(s,0)-V_T(t-\e,0)\\
&\qq+\dbE\int_s^{T-\e}|u-\bar \Th^* X-\bar v^*|^2dt-\dbE\lan [P(T-\e)+2\bar\eta(T-\e)]X(T-\e), X(T-\e)\ran.
\end{align*}
Let $\e\rightarrow 0,$ we have
\begin{align*}
 &\dbE_s\int_s^{T}f(t,X,u)dt
=\lan\bar P(s)\xi+2\bar\eta(s),\xi\ran+V_T(s,0)-V_T(t^-,0)\\
&\qq+\dbE\int_s^{T}|u-\bar \Th^* X-\bar v^*|^2dt-\dbE\lan [P(T^-)+2\bar\eta(T^-)
]X(T), X(T)\ran.
\end{align*}
We also note
that
\begin{align*}&J_T(s,\xi ;u(\cd))=\dbE_s\Big(\int_s^{T-\e}f(t,X,u)dt+V_T(t,X(T))\Big)\\&\q=\lan\bar P(s)\xi+2\bar\eta(s),\xi\ran+V_T(s,0)+\dbE\int_s^{T}|u-\bar \Th^* X-\bar v^*|^2dt\\
&\qq+\dbE_s\Big(\lan [P(T)-P(T^-)]X(T)+2 [\bar\eta(T)-\bar\eta(T^-)], X(T)\ran+V_T(t,0)-V_T(t^-,0)\Big).\end{align*}
From \eqref{singularopt} and $P(T^-)\leq P(T)$, we know $\bar X^*(T)$ is the pointwise minimum point of $$\lan [P(T)-P(T^-)] x+2[\bar\eta(T)-\bar\eta(T^-)], x\ran+V_T(t,0)-V_T(t^-,0)$$
as a function of $x\in\dbR^n$. Moreover, \eqref{singularcost} says that the conditional expectation of the minimum is 0.
Hence we have
$$J_T(s,\xi ;u(\cd))\geq \lan\bar P(s)\xi+2\bar\eta(s), \xi\ran+V_T(s,0)=V_T(s,\xi),$$
where
the equality
is achieved at $u(\cd)=\bar u^{\bar\Th^*,\bar v^*}(\cd)\in\sU[s,T]$.

It should be noted that the above cannot be used as a proof for the optimality of $(\bar\Th^*(\cd),\bar v^*(\cd))$ because it is necessary that  $\bar X^*(\cd)$ is the optimal trajectory when justifying  \eqref{singularopt} and \eqref{singularcost}. In this paper, we will provide a different approach. We also want to emphasize that $(\bar\Th^*(\cd),\bar v^*(\cd))$ cannot be replaced by $(\bar\Th^\circ(\cd),\bar v^\circ(\cd))$ since it might not be admissible.

\end{remark}

We will prove this main result in
Section \ref{sec:mr}. For the reader's
convenience, let us
 summarize the results obtained in the new framework in the following figure.

\begin{figure}[htbp]
\centering
\resizebox{0.7\textwidth}{!}{
\begin{tikzpicture}[
    >=Stealth,
    node distance=1.0cm and 1cm, 
    block/.style={
        draw,
        rectangle,
        rounded corners,
        minimum height=3.2em,
        text width=3.3cm,         
        align=center,
        font=\small\sffamily,
        inner sep=4pt             
    },
    terminal/.style={
        block,
        fill=green!5,
        text width=5cm,
        thick
    }
]


\coordinate (E) at (5.2,4.5) {};
\node[block, left=of E] (A) {Generalized closed-loop solvability };
 \node[block, right=of A] (B) {Open-loop solvability};
\node[block, left=of A] (C) { Piecewisely local closed-loop solvability};

\node[block, above=of B] (E) { Closed-loop solvability};
\node[block, above=of A] (F) { $L^2$-regular solution of DRE and BSDE};
\node[block, above=of C] (G) { Uniform Convexity};
 \draw[double distance=1pt, -{Stealth[length=3mm]}, thick] (G) -- (F);
  \draw[double distance=1pt, {Stealth[length=3mm]}-{Stealth[length=3mm]}, thick] (F) -- (E);
   \draw[double distance=1pt, -{Stealth[length=3mm]}, thick] (E) -- (B);
   \draw[double distance=1pt, {Stealth[length=3mm]}-{Stealth[length=3mm]}, thick] (B) -- (A);
 \draw[double distance=1pt, -{Stealth[length=3mm]}, thick] (A) -- (C);
\end{tikzpicture}
}
\caption{Non-Homogeneous  Problems over Finite-Horizon }
\label{f1}
\end{figure}
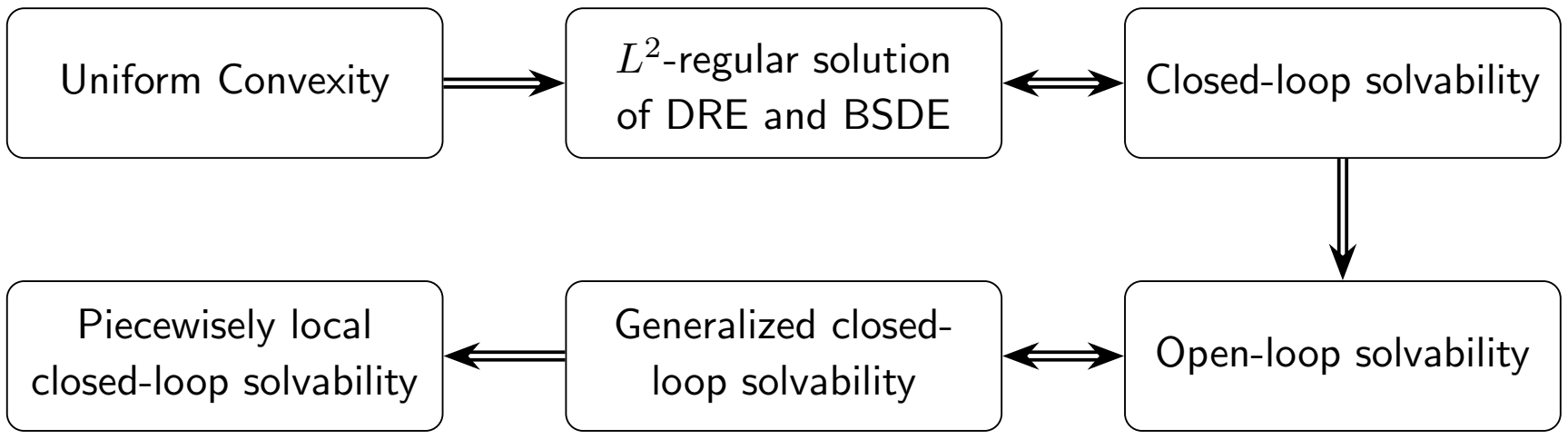

\section{Regularized Problems}\label{sec:rp}
This section begins with  a sequence of regularized  problems, which are essential in our proof.
By Theorem \ref{thm1},
the finiteness leads to the convexity of the cost functional. To achieve the uniform convexity, we introduce the following regularized cost functional:
$$J_T^{\d}(s, \xi;u(\cd))=J_T(s,\xi ;u(\cd))+\d\dbE_s\int_s^T|u(t)|^2dt,$$
which
allows us to consider the following regularized control problem:\ms

\noindent {\bf Problem (LQ)$^{\d}_{T}$:} for any $(s, \xi)\in\sD$, find a $\bar u^\d(\cd)\in \sU[s,T]$ such that
\begin{equation*}
J^{\d}_{T}(s, \xi;\bar u^\d(\cd))=\essinf_{u(\cd)\in \sU[s,T]}J^{\d}_{T}(s, \xi; u(\cd))=V^{\d}_{T}(s, \xi).
\end{equation*}

By Theorem \ref{thm1}, Problem (LQ)$^{\d}_{T}$ is closed-loop solvable with  the unique optimal  $L^2$-closed-loop strategy
\begin{align*}\begin{cases}&\bar \Th^\d(\cd)=-(R+D^\top {\bar P^\d} D)^{-1}(B^\top {\bar P^\d}+D^\top {\bar P^\d}C+S)\\
&\bar  v^\d(\cd)=-(R+D^\top\bar P^\d D)^{-1}(B^\top\bar\eta^\d+D^\top\bar\zeta^\d+D^\top \bar P^\d\sigma+r),
\end{cases}
\end{align*}
where $$(\bar P^\d(\cd),\bar \eta^\d(\cd),\bar\zeta^\d(\cd))\in AC(0,T;\dbS^n)\times S^2_\dbF(0,T;\dbR^n)\times L^2_\dbF(0,T;\dbR^n)$$ is the strongly regular solution to
\begin{align}\label{31Riccatinot22}
\begin{cases}& \dot {\bar P}^\d+A^\top {\bar P^\d}+{\bar P^\d}A+C^\top {\bar P^\d} C+Q\\
&\q-(B^\top {\bar P^\d}+D^\top {\bar P^\d}C+S)^\top(R+\d I+D^\top {\bar P^\d} D)^{-1}(B^\top {\bar P^\d}+D^\top { {\bar P^\d}}C+S)=0,\\
&d\bar \eta^\d=\bar \zeta^\d dW-(A^\top\bar  \eta^\d+C^\top\bar \zeta^\d+\bar P^\d b+q)dt\\
&\q+(B^\top\bar P^\d+D^\top\bar P^\d C +S)^\top(R+D^\top\bar P^\d D)^{-1}(B^\top\bar \eta^\d+D^\top\bar \zeta^\d+D^\top \bar P^\d\sigma+r)dt,\\
&R+D^\top {\bar P^\d} D\geq \d I,~
{\bar P^\d}(T)=G,~\bar \eta^\d(T)=g.\\
\end{cases}
\end{align}

Now, we can show that the value of  Problem (LQ)$_{T}$ at any $(s,\xi )\in\sD$ can be approximated through the $L^2$-closed-loop strategies $\{\bar \Th_\d(\cd)\}$.

\begin{proposition} \label{31themfiniteasy}Suppose that Problem (LQ)$ _{T}$  is finite. Then for any $(s, \xi)\in\sD$,
$$\lim_{\d\rightarrow 0^+} J_T(s, \xi; u^{\bar\Th^\d,\bar v^\d}(\cd))=\lim_{\d\rightarrow 0^+} V^{\d}_{T}(s, \xi)=V_T (s, \xi).$$

\end{proposition}

\begin{proof}
For any $(s,\xi)\in\sD$, it follows that
\begin{align*}
V_T(s,\xi)
\leq J_T(s,\xi;u^{\bar\Th^\d,\bar v^\d}(\cd))
\leq J_T^\d(s,\xi;u^{\bar\Th^\d,\bar v^\d}(\cd))
=V_T^\d(s,\xi).
\end{align*}
On the other hand, for every $u\in\sU[s,T]$, optimality gives
$$
V_T^\d(s,\xi)
\leq J_T^\d(s,\xi;u(\cd))
=
J_T(s,\xi;u(\cd))
+\d\dbE_s\int_s^T|u(t)|^2dt.
$$
Letting $\d\to0^+$ and then taking the essential infimum over
$u(\cd)s\in\sU[s,T]$, we obtain
$$
\limsup_{\d\to0^+}V_T^\d(s,\xi)
\leq
\essinf_{u\in\sU[s,T]}J_T(s,\xi;u)
=
V_T(s,\xi).
$$
The proof is complete.
\end{proof}

The above theorem
reveals
a way to identify a sequence of $L^2$-feedback strategies whose realizations are asymptotically optimal Problem (LQ)$_T $ at any initial.
If we further assume that Problem (LQ)$_T $ is open-loop solvable, we can identify one particular optimal control which admits the least $L^2$-norm among all possible optimal controls.

\begin{lemma} \label{31lemmmincontol}
Suppose Problem (LQ)$_T $ is open-loop-solvable at $(s, \xi)\in\sD$ and  $\bar u(\cd)\in\sU[s,T]$ is any optimal open-loop control. Then there exists a sequence $\{\d_j\}\downarrow 0$  and a $\bar u^*(\cd)\in\sU[s,T]$, which is an optimal control of Problem (LQ)$_T$ such that
 \begin{align}\label{cfatour0}\dbE\Big( I(\Omega_\ell)\int_s^T|\bar u^*(t)-u^{\d_j}(t)|^2dt\Big)\rightarrow 0,\text{ and }\dbE_s \int_s^T|\bar u^*(t)-u^{\d_j}(t)|^2dt\rightarrow 0,\end{align}
 for any $\ell>0$ with $$\Omega_\ell:=\Big\{\dbE_s\int_s^T |\bar u(t)|^2dt\leq \ell\Big\}.$$
Moreover, $\bar u^*(\cd)$ admits the infimum $L^2$-energy conditional on $\cF_s$, i.e.,
\begin{align}\label{cfatour}\dbE_s\int_s^T |\bar u^*(t)|^2dt\leq \dbE_s\int_s^T |\bar u(t)|^2dt.\end{align}


\end{lemma}

\begin{proof}
Fix an optimal control $\bar u(\cd)\in\sU[s,T]$ and  let
$\bar u^\d(\cd)$ the optimal control Problem (LQ)$_T^\d$.
Note that
\begin{align*}
&V_T(s,\xi)
+\d\dbE_s\int_s^T|\bar u^\d(t)|^2dt
\leq
J_T(s,\xi;\bar u^\d(\cd))
+\d\dbE_s\int_s^T|\bar u^\d(t)|^2dt\\
&=V_T^\d(s,\xi)\leq
V_T(s,\xi)
+\d\dbE_s\int_s^T|\bar u(t)|^2dt.
\end{align*}
Consequently,
\begin{equation}\label{conditional-energy-bound}
\dbE_s\int_s^T|\bar u^\d(t)|^2dt
\leq\dbE_s\int_s^T|\bar u(t)|^2dt,
\q\text{a.s.-}d\dbP,
\end{equation}
and
\begin{align}\label{J-V}
0\leq J_T(s,\xi;\bar
u^\d(\cd))-V_T(s,\xi)
\leq\d\dbE_s\int_s^T|\bar u(t)|^2dt.
\end{align}

By the definition of $\Omega_\ell$, we have
 $\Omega_\ell\in\mathcal F_s$,
$\Omega_\ell\uparrow\Omega$ up to a $\dbP$-null set with
$$
\dbE\int_s^T|I(\Omega_\ell)\bar u^\d(t)|^2dt\leq \ell.
$$
By weak compactness and a diagonal extraction, there exists
a sequence $\d_j\downarrow0$ such that for every integer
$\ell\geq1$,
$$
I(\Omega_\ell)u^{\d_j}(\cd)
\rightarrow \bar u_\ell^*(\cd)
\quad\text{ weakly in }L^2_\dbF(s,T;\dbR^m).
$$
Moreover, there exists a uniform $\bar u^*(\cd)$ independent of $\ell$ such that for each integer $\ell>0,$
\begin{align}\label{weakd_j}
I(\Omega_\ell)u^{\d_j}(\cd)
\rightarrow I(\Omega_\ell)\bar u^*(\cd)=\bar u_\ell^*(\cd)
\quad\text{ weakly in }L^2_\dbF(s,T;\dbR^m).
\end{align}

 Now let us show  $\bar u^*(\cd)\in\sU[s,T]$. Weak lower semicontinuity and
\eqref{conditional-energy-bound}  lead to
\begin{align*}
&\dbE\left[I(M\cap\Omega_\ell)\int_s^T|\bar u^*(t)|^2dt\right]
\leq\liminf_{j\to\infty}
\dbE\left[I(M\cap\Omega_\ell)\int_s^T|u^{\d_j}(t)|^2dt\right]\leq\dbE\left[I(M\cap\Omega_\ell)\int_s^T|\bar u(t)|^2dt\right].
\end{align*}
Taking all possible $\ell$ and $M\in\cF_s$, we obtain
$$
\dbE_s\int_s^T|\bar u^*(t)|^2dt
\leq\dbE_s\int_s^T|\bar u(t)|^2dt<\infty,
\qquad\text{a.s.},
$$
i.e., $\bar u^*(\cd)\in\sU[s,T]$ and \eqref{cfatour} holds.

We next show that $\bar u^*(\cd)\in\sU[s,T]$ is optimal for Problem (LQ)$_T$ at $(s,\xi)$. Note that  the mapping
$$
v(\cdot)\in L^2_\dbF(s,T;\dbR^m)\longmapsto\dbE[J_T^0(s,0;v(\cdot))]\geq 0
$$
is a continuous nonnegative quadratic form  and is therefore weakly lower
semicontinuous. For any optimal control $\bar u(\cd)$, we have
\begin{align*}
&0
\leq
\dbE\left[
J_T^0\big(s,0;I(\Omega_\ell)(\bar u^*(\cdot)-\bar u(\cdot))\big)
\right]\leq\liminf_{j\to\infty}
\dbE\left[
J_T^0\big(s,0;I(\Omega_\ell)(u^{\d_j}(\cdot)-\bar u(\cdot))\big)
\right]\\
&\q\leq\d_j\liminf_{j\to\infty}
\dbE\left[
I(\Omega_\ell)\dbE_s\int_s^T|\bar u(t)|^2dt
\right]=\lim_{j\to\infty}\d_j\ell=0.
\end{align*}
In the last line, we used \eqref{J-V}. Consequently,
$$
I(\Omega_\ell)
\big(J_T(s,\xi;\bar u^*(\cdot))-V_T(s,\xi)\big)=0,
\q\text{a.s.}
$$
Since $\Omega_\ell\uparrow\Omega$, $\bar u^*(\cdot)$ is optimal.

Applying \eqref{conditional-energy-bound} with
$\bar u^*(\cdot)$ in place of $\bar u(\cdot)$ yields
$$
\dbE_s\int_s^T|\bar u^\d(t)|^2dt
\leq\dbE_s\int_s^T|\bar u^*(t)|^2dt.
$$
Together with weak lower semicontinuity, this implies
\begin{align*}
&\dbE\left[I(\Omega_\ell)\int_s^T|\bar u^*(t)|^2dt\right]
\leq\liminf_{j\to\infty}
\dbE\left[I(\Omega_\ell)\int_s^T|\bar u^{\d_j}(t)|^2dt\right]\\
&\q\leq\limsup_{j\to\infty}
\dbE\left[I(\Omega_\ell)\int_s^T|\bar u^{\d_j}(t)|^2dt\right]\leq\dbE\left[I(\Omega_\ell)\int_s^T|\bar u^*(t)|^2dt\right].
\end{align*}
 Since weak convergence (see \eqref{weakd_j})
together with convergence of norms implies strong
convergence in a Hilbert space,
\begin{equation}\label{localized-strong-convergence}
\lim_{j\to\infty}
\dbE\left[
I(\Omega_\ell)\int_s^T
|\bar u^{\d_j}(t)-\bar u^*(t)|^2dt
\right]=0.
\end{equation}
Moreover,
\begin{align*}\dbP\Big(\dbE_s\int_s^T
|\bar u^{\d_j}(t)-\bar u^*(t)|^2dt\geq \e\Big)\leq \dbP(\Omega_\ell)+\frac1\e\dbE\left[
I(\Omega_\ell)\int_s^T
|\bar u^{\d_j}(t)-\bar u^*(t)|^2dt
\right]\rightarrow0.
\end{align*}
Thus, $\dbE_s\int_s^T
|\bar u^{\d_j}(t)-\bar u^*(t)|^2dt\rightarrow 0$ in probability. Through the diagonal extraction method, taking a subsequence.
For simplicity, still the subsequence
by $\{\d_j\}$.
It follows,
$$\dbE_s\int_s^T
|\bar u^{\d_j}(t)-\bar u^*(t)|^2dt\rightarrow 0\text{ a.s. on each } \Omega_\ell.  $$
The arbitrariness of integer $\ell>0$
affirms that  \eqref{cfatour0} holds. The proof is complete.
\end{proof}

Take $\bar u^{\d_j}(\cd)=u^{\bar\Th^{\d_j},\bar v^{\d_j}}(\cd)$ in the above lemma that
is an optimal open-loop control at $(s,\xi)$ for Problem (LQ)$_T^\d$ and let $\bar u^*(\cd)$ be its limit
that is also an optimal control  for Problem (LQ)$_T$ at $(s,\xi)$.  The verification theorem yields  the following forward-backward system verifying the stationarity condition:
\begin{align}\label{optimalXYdelta}
\begin{cases}
&d\bar X^{\d_j}=[A\bar X^{\d_j} + B \bar u^{\d_j}  +b]dt+[C\bar X^{\d_j}  + D\bar u^{\d_j} +\sigma]dW,\\
&d\bar Y^{\d_j}=-\big[A^\top Y^{\d_j}+C^\top \bar Z^{\d_j}
+Q\bar X^{\d_j}+S^\top \bar u^{\d_j}+q\big]dt+\bar Z^{\d_j} dW,\\
&\bar X^{\d_j}(s)=\xi,~\bar Y^{\d_j}(T)=G\bar X^{\d_j}(T)+g,\\
&R\bar u^{\d_j}+B^\top \bar Y^{\d_j}+D^\top \bar Z^{\d_j}+r=0,\text{ a.s.-}dt\times d\dbP,
\end{cases}
\end{align}
and
\begin{align}\label{optimalXYstar}
\begin{cases}
&d\bar X^*=[A\bar X^* + B \bar u^*  +b]dt+[C\bar X^*  + D\bar u^* +\sigma]dW,\\
&d\bar Y^*=-\big[A^\top\bar  Y^*+C^\top \bar Z^*+Q\bar X^*+S^\top \bar u^*+q\big]dt+\bar Z^*dW,\\
&\bar X^*(s)=\xi,~\bar Y^*(T)=G\bar X^*(T)+g,\\
&R\bar u^*+B^\top \bar Y^*+D^\top \bar Z^*+r=0,\text{ a.s.-}dt\times d\dbP.
\end{cases}
\end{align}

On $[s,T]$ define
$$\bar\eta^{\d_j}:=\bar Y^{\d_j}-\bar P^{\d_j}\bar X^{\d_j}\text{ and }\bar\eta^*:=\bar Y^*-\bar P^*\bar X^*.$$
By Theorem \ref{thm1}, we know $\bar\eta^\d(\cd)$ and $\bar\eta^*(\cd)$ are independent of the choice of $(s,\xi )$. By the arbitrariness of $(s,\xi)\in\sD,$
$\bar\eta^{\d_j}(\cd)$ and $\bar\eta^*(\cd)$ are well-defined stochastic processes on $[0,T]$. Moreover,
$$V_T(s,\xi)=\lan\bar P(s)\xi+2\bar\eta^*(s),\xi\ran+V_T(s,0).$$
Next, we proceed with the following proposition.

\begin{proposition}\label{corweak}Suppose Problem (LQ)$_T $ is open-loop solvable.

{\rm (1).} For each $t\in[0,T]$,
\begin{align}\label{poincoeta}\lim_{j\rightarrow \infty}\dbE |\bar\eta^{\delta_j}(t)-\bar\eta^*(t)|^2=0 \text{ a.s.}\end{align}

{\rm (2).}
For each $s\in(0,T]$, $\bar \eta^*(s^-)=\lim_{t\rightarrow s^-}\bar\eta^*(t)$ exists with $$ \lim_{t\rightarrow s^-}\dbE|\bar\eta^*(t)-\bar \eta^*(s^-)|^2\rightarrow 0 \text{ a.s.}$$

{\rm (3).} For each $t\in[s,T]$, it follows that
\begin{align}\label{conY}\bar P(t)\bar X^*(t)+\bar\eta^*(t)=\bar P(t^-)\bar X^*(t^-)+\bar\eta^*(t^-) \text{ a.s.}\end{align}

{\rm (4).} For each $s\in(0,T]$, $V_T(s^-,0)$ exists with $V_T(s^-,0)\leq \dbE_{s^-}V_T(s,0)$.
\end{proposition}

\begin{proof} (1).
Having
$$\lim_{j\rightarrow \infty}\dbE_s\int_s^T|\bar u^{\d_j}(t)-\bar u^*(t)|^2dt=0,$$
it follows that
\begin{align*}
&\dbE_s \sup_{t\in[s,T]}|\bar Y^{\d_j}(t)-\bar Y^*(t)|^2
+\dbE_s \int_s^T|\bar Z^{\d_j}(t)-\bar Z^*(t)|^2dt\\
&\quad\le K\left(
\dbE_s \sup_{t\in[s,T]}|\bar X^{\d_j}(t)-\bar X^*(t)|^2
+\dbE_s \int_s^T|\bar u^{\d_j}(t)-\bar u^*(t)|^2dt
\right)
\longrightarrow0,
\end{align*}
where $K$ is independent of $\delta$. Note that $\bar P^\d(t)\rightarrow \bar P(t)$ for each $t\in[0,T]$, \eqref{poincoeta} holds by taking $s=0$.\ss

(2). Since $\bar X^*(\cd),\bar Y^*(\cd)\in \sS^2_\dbF(s,T;\dbR^n)$ and $\bar P(\cd)$ is bounded and is  right-continuous with left-limit, the result holds directly.\ss

(3). It holds by the continuity of $\bar Y^*(\cd)=\bar P(\cd)\bar X^*(\cd)+\bar\eta(\cd)$.\ss

(4). For $t>s$, the Bellman principle yields that
\begin{align*}&V_T(s,\xi)=\dbE_s\Big(\int_s^tf(t,\bar X^*,\bar u^*)dr+ V_T(t,\bar X^*_t)\Big)\\
&=\dbE_s\Big( \int_s^tf(t,\bar X^*,\bar u^*)dr+\lan \bar P\bar X^*(t)+2\bar\eta^*(t),\bar X^*(t) \ran+V_T(t,0)\Big).\end{align*}
This is to say
\begin{align*}&\dbE_sV_T(t,0)=V_T(s,\xi)-\dbE_s\int_s^tf(t,\bar X^*,\bar u^*)dr-\dbE_s \lan \bar P(t)\bar X^*(t)+2\bar\eta^*(t),\bar X^*(t) \ran.\end{align*}
Provided that $\bar P(\cd)$ is bounded with left-limits  and $\bar\eta^*(\cd)$
admits left-limits in $L^2$ sense. Moreover
by \eqref{conY},
\begin{align*}&\dbE_s\Big(V_T(t,0)-V_T(t^-,0)\Big)= \dbE_s\lan \bar P(t^-)\bar X^*(t)+2\bar\eta^*(t^-),\bar X^*(t) \ran- \dbE_s\lan \bar P(t)\bar X^*(t)+2\bar\eta^*(t),\bar X^*(t) \ran\\
&\q= \dbE_s\lan [\bar P(t)-\bar P(t^-)]\bar X^*(t),\bar X^*(t)\ran\geq 0.\end{align*}
by the arbitrariness of $s<t$, the proof is complete.
\end{proof}

\begin{remark}\rm  Because $\bar P^\d(\cd)$ is continuous while $\bar P(\cd)$ can be discontinuous,  it is not necessary that
$$\lim_{\d\rightarrow 0^+}\dbE\sup_{0\leq t\leq T}|\bar\eta^\delta(t)-\bar\eta^*(t)|^2=0.$$
This is why it is not well-posed to take $\d\rightarrow 0^+$ in \eqref{31Riccatinot22} directly.
\end{remark}

We proceed with the following lemma from \cite[Proposition 6.1]{Mei-2026}.

\begin{proposition} Suppose Problem (LQ)$_T $ is open-loop solvable (consequently Problem (LQ)$^0_T $ is open-loop solvable, see Theorem \ref{thm1}).
There exists a decomposition $\{[t_k,s_k):k=1,2\cdots\}$ of $[0,T)$ such that
on each $[t_k,s_k)$, for  any $\e\in(0, s_k-t_k)$, it follows that
$$\lim_{\d\rightarrow0^+}\int_{t_k}^{s_k-\e}|\bar\Th^\d(t)-\bar\Th^*(t)|^2dt=0.$$
\end{proposition}

\section{Proof of Main Results}\label{sec:mr}
\begin{proof}[Proof of  in  Theorem \ref{31thmclosedloopsolv}.]
(1). We first restrict our attention to
$$\Omega_\ell=\Big\{\dbE_s\int_s^T|\bar u^*(t)|^2dt<\ell\Big\}.$$ For simplicity, we omit the indicator $I(\Omega_\ell)$ in what follows.

We have obtained  \begin{align*}\begin{cases}
&\bar\Th^\d(\cd)\rightarrow\bar\Th^*(\cd), \text{a.s.-$dt$},\\
&\ds\dbE \Big(\int_s^T|\bar u^{\d_j}(t)-\bar u^*(t)|^2dt\Big)\rightarrow 0,\\
&\ds\dbE\sup_{s\leq t\leq T}|X(t;s, \xi;\bar u^{\d_j}(\cd))-X(t;s, \xi;\bar u^*(\cd))|^2\rightarrow 0,\\
& \bar u^{\d_j}(\cd)=\bar \Th ^{\d_j}(\cd) X(\cd;s, \xi;\bar u^{\d_j}(\cd))+\bar v^{\d_j}(\cd)\text{ in }L_\dbF^2(s,T;\dbR^m).
\end{cases}
\end{align*}

Take a further subsequence $\d_j\rightarrow 0^+$ such that
$$\sum_{k=1}^\infty\dbE\Big(\int_s^T|\bar u^{\d_{j+1}}(t)-\bar u^{\d_j}(t)|^2dt\Big)<\infty.$$
The Borel--Cantelli lemma yields that
$\bar u^{\d_j}(\cd)\rightarrow\bar u^*(\cd)\text{ a.s.-}dt\times d\dbP.$
Then
\begin{align*}&\bar v^{\d_j}(\cd)=\bar u^{\d_j}(\cd)-\bar \Th  ^{\d_j}(\cd) X(\cd;s,\xi ;\bar u^{\d_j}(\cd))\\
&\q\rightarrow \bar u^*(\cd)-\bar \Th  ^{*}(\cd) X(\cd;s,\xi ;\bar u^{*}(\cd))=:\bar v^*(\cd)\text{ a.s.-}dt\times d\dbP.\end{align*}
Since the choice $\delta_j$ is independent of $(s,\xi)$,  $\bar v^*(\cd)$ is independent of $(s,\xi).$
Given $\bar u^*(\cd)\in L^2_\dbF(s,T;\dbR^m),$ \begin{equation}\label{optiustar}\bar u^*(\cd)=\bar \Th  ^{*}(\cd) X(\cd;s,\xi ;\bar u^{*}(\cd))+\bar v^*(\cd)\text{ in } L^2_\dbF(s,T;\dbR^m).\end{equation}

By the arbitrariness of integer $\ell>0$ for $\Omega_\ell$,
$$\bar u^*(\cd)=\bar \Th  ^{*}(\cd) X(\cd;s,\xi ;\bar u^{*}(\cd))+\bar v^*(\cd)\text{ in } \sU[s,T].$$
This confirms
that
$(\bar\Th^*,\bar v^*)$ is an optimal admissible closed-loop strategy.
\ss

(2). Recall the decomposition $\{[t_k,s_k):k\in K\}$ of $[0,T)$. Note that at $(0,\xi)\in\sD$,
$$\dbE\int_{t_k}^{s_k-\e}|\bar v^*(t)|^2dt=\dbE\int_{t_k}^{s_k-\e}|\bar u^*(t)-\bar \Th  ^{*}(t) X(t;0,\xi ;\bar u^{*}(\cd))|^2dt<\infty.$$
This yields that $\bar v^*(\cd)\in L^2(t_k,s_k-\e;\dbR^m).$ Moreover, it follows that
\begin{align}&\dbE\int_{t_k}^{s_k-\e}|\bar v^{\d_j}(t)-\bar v^*(t)|^2dt\leq 3\dbE\int_{t_k}^{s_k-\e}|\bar u^{\d_j}(t)-\bar u^*(t)|^2d\nonumber\\
&\q+3\dbE\int_{t_k}^{s_k-\e}|\bar \Th  ^{\d_j}(t) [X(\cd;0,\xi ;\bar u^{\d_j}(\cd))- X(t;0,\xi ;\bar u^*(\cd))]|^2dt\nonumber\\
&\q+3\int_{t_k}^{s_k-\e}|\bar \Th  ^*(t)-\bar \Th  ^{\d_j}(t)|^2dt\cdot \dbE\sup_{t\in [t_k,s_k-\e]}|X(t;0,\xi ;\bar u^*(\cd))|^2\rightarrow 0.\label{L2v}\end{align}


(3). Let us show the convergence of the BSDE on $[t_k,s_k-\e]$.
Recall $$(\bar\eta^\d(\cd),\bar\zeta^\d(\cd))\in S^2_\dbF(t_k,s_k-\e;\dbR^n)\times  L^2_\dbF(t_k,s_k-\e;\dbR^n)$$
is the $L^2$-regular solution of
\begin{align*}&d\bar \eta^\d=\bar \zeta^\d dW-(A^\top\bar  \eta^\d+C^\top\bar \zeta^\d+\bar P^\d b+q)dt+(B^\top\bar P^\d+D^\top\bar P^\d C +S)^\top\bar v^\d  dt\end{align*}
 on $[t_k,s_k-\e]$.
 Since $\bar v^*(\cd)\in L_\dbF^2(t_k,s_k-\e;\dbR^m)$, we  let
 $$(\bar\eta,\bar \zeta)\in S^2_\dbF(t_k,s_k-\e;\dbR^n)\times  L^2_\dbF(t_k,s_k-\e;\dbR^n)$$
 be the solution to the BSDE on $[t_k,s_k-\e]$
 \begin{align}\label{BSDEke}\begin{cases}&d \eta= \zeta dW-(A^\top \eta+C^\top \zeta+\bar P b+q)dt+(B^\top\bar P+D^\top\bar P C +S)^\top\bar v^* dt,\\
 &\eta(s_k-\e)=\bar\eta^*(s_k-\e).\end{cases}\end{align}

 Provided that $$\sup_{t\in[t_k,s_k-\e]}|\bar P^\d(t)-\bar P(t)|\rightarrow 0,\text{ and }\dbE\Big(\int_{t_k}^{s_k-\e}|\bar v^{\d_j}(t)-\bar v^*(t)|^2dt\Big)\rightarrow 0,$$
we have
$$\dbE\sup_{t\in[t_k,s_k-\e]}|\bar\eta^\d(t)-\eta(t)|^2+\dbE\Big(\int_{t_k}^{s_k-\e}|\bar\zeta^\d(t)-\zeta(t)|^2dt\Big) \rightarrow 0.$$
By Proposition \ref{corweak},  $\eta(\cd)=\bar\eta(\cd)$ in $S_\dbF^2(t_k,s_k-\e;\dbR^n)$. Write $\bar\zeta(\cd):=\zeta(\cd)$ in $L_\dbF^2(t_k,s_k-\e;\dbR^n)$.

Note that
$$(R+D^\top \bar P^\d D)\bar v^\d+ B^\top\bar \eta^\d+D^\top\bar \zeta^\d+D^\top \bar P^\d\sigma+r=0$$
Picking an appropriate subsequence $\d_j\rightarrow 0$ to ensure the pointwise convergence, we have
$$(R+D^\top \bar P D)\bar v^*+ B^\top\bar \eta+D^\top\bar \zeta+D^\top \bar P\sigma+r=0\text{ a.s.-}dt\times d\dbP.$$
This yields the following representation
$$\bar v^*(\cd)=\bar v^\circ(\cd)+\bar \phi^*(\cd)\text{ a.s.-}dt\times d\dbP,$$
for some $\bar \phi^*(\cd)$ satisfying
$(R+D^\top \bar P D)\bar \phi^*=0\text{ a.s.-}dt\times d\dbP.$
Because $\bar v^*(\cd)\in L^2_\dbF(t_k,s_k-\e;\dbR^m)$ and  $\lan \bar v^\circ(\cd),\bar\phi^*(\cd)\ran=0$, a.s.-$dt\times d\dbP$, we have
$\bar v^\circ(\cd),\bar \phi^*(\cd)\in L^2_\dbF(t_k,s_k-\e;\dbR^m).$  Finally, we substitute such a representation into \eqref{BSDEke} and hence \eqref{DREk} holds.\ss

(4).  Using the Bellman principle and the existence of the left-limit in Proposition \ref{corweak}, it follows that   \begin{align*}&V_T(s,\xi)=\dbE_s\Big(\int_s^t f(t,\bar X^*,\bar u^*)dr+\lan \bar P(t^-)\bar X^*(t)+2\bar \eta(t^-),\bar X^*(t)\ran+V_T(t^-,0)\Big)\nonumber\\
&\q=\dbE_s\Big(\int_s^t f(t,\bar X^*,\bar u^*)dr+\lan \bar P(t)\bar X^*(t)+2\bar \eta(t),\bar X^*(t)\ran+V_T(t,0)\Big)\end{align*}
for any $(s,\xi)\in\sD.$ Together with \eqref{conY},
the proof is complete.
\end{proof}

Until now, we have proven that
piecewise-local well posedness
of the DRE and BSDE on $[0,T]$.
Next, let us see how this
piecewise-local well posedness refines to a global one. The following is the result.

\begin{proposition}\label{prop61} Suppose Problem (LQ)$_T $ is open-loop solvable with $V_T (s,\xi )=\lan \bar P(s)x,x\ran.$

{\rm (1).} If $\{(\bar\Th^\d)^\top(B^\top\bar \eta^\d+D^\top\bar \xi^\d+D^\top \bar P^\d\sigma+r)\}$ and $\{(B^\top {\bar P^\d}+D^\top {\bar P^\d}C+S)^\top(R+\d I+D^\top {\bar P^\d} D)^{-1}(B^\top {\bar P^\d}+D^\top { {\bar P^\d}}C+S)\}$ are uniformly integrable on $[0,T]$, then $(\bar P(\cd),\bar\eta^*(\cd),\bar\xi^*(\cd))$ is a regular solution to \eqref{BSDE1}.

{\rm (2).} If $\{|\bar \Theta^\d|^2\}$
 is uniformly integrable on $[0,T]$, Problem (LQ)$_T $ is closed-loop solvable and  $(\bar\Th^*(\cd),\bar v^*(\cd))\in \BU[0,T]$ is   an $L^2$-optimal closed-loop strategy.

\end{proposition}

\begin{proof} (1). Take $\d\rightarrow0^+$ in \eqref{31Riccatinot22}. With the uniform integrability assumed,  $(\bar\eta(\cd),\bar\xi(\cd))$ is a regular solution to \eqref{BSDE1}.

 (2). By virtue of
 the uniform integrability,
 $$\int_0^T|\bar\Th^\d(t)-\bar\Th^*(t)|^2dt\rightarrow 0.$$
 By virtue of \eqref{L2v}, we have
 $$\dbE\int_0^T|\bar v^\d(t)-\bar v^*(t)|^2dt\rightarrow 0.$$
 Then \eqref{DREk} holds on $[0,T].$ Consequently,  Problem (LQ)$_T $ is closed-loop solvable and  $(\bar\Th^*(\cd),\bar v^*(\cd))\in \BU[0,T]$ is   an $L^2$-optimal closed-loop strategy.
\end{proof}

Finally, let us present an example for which the DRE and BSDE   admit  regular solutions 
owing to the uniform integrability as claimed in (1) of Proposition \ref{prop61}, while  an $L^2$-regular solution does not exist. This example shows that the absolute continuity of the value function is merely necessary for closed-loop solvability.

\begin{example}\label{31examplePdis4} \rm
Consider an ODE $$dX(t)=u(t)dt$$
with the cost functional ($T=1$)
$$J_T (s,\xi ;u(\cd))=\int_s^1\Big((1-t) u(t)+X(t)+1\Big)^2dt.$$
The value function $V _T(s,\xi )=0$ for $s\in [0,1]$ with $\bar P(\cd)=0.$  The above problem is open-loop solvable and thus generalized closed-loop solvable.

Consider the regularized problem where  the cost functional is uniform convex and the homogeneous $L^2$-feedback strategy exists uniquely.  the differential Riccati equation is stated as
\begin{align*}
\begin{cases}&\dot {\bar  P}^\d+1-( \bar P^\d+1-t)^2 / [\d+(1-t)^2] =0, ~t\in(0,1)\\
& \bar P^\d(1)=0.
\end{cases}
\end{align*}

 Detailed calculation yields that
$$V_T^{\d}(s,\xi )\leq J_T^{\d}(s,\xi ;0)=\int_s^1X(t)^2=(1-s)x^2.$$
Then  $$0\leq ( \bar P^\d+1-t)^2 / [\d+(1-t)^2]\leq 4( 1-t)^2 / [\d+(1-t)^2]\leq 4.$$
Therefore, $\{( \bar P^\d+1-t)^2 / [\d+(1-t)^2]:\d>0\}$ is uniformly integrable. This allows us to take $\d\rightarrow 0^+$ which leads to the differential Riccati equation
\begin{align*}
\begin{cases}&\dot { \bar P}+1-( \bar P+1-t)^2  [(1-t)^2]^{\dagger} =0, ~t\in(0,1),\\
&  \bar P(1)=0.
\end{cases}
\end{align*}
 One can  see that $\bar P(\cd)=0$ is a regular solution but not an $L^2$-regular solution  as $\bar\Th(t)=-(1-t)^{-1}.$

$$d\bar \eta^\d=-\Big(1-\frac{(\bar P^\d(t) +(1-t))(\bar \eta^\d(t)+(1-t))}{\d+(1-t)^2}\Big)dt\text{ with }\eta^\d(T)=0$$
 One can see that $\bar P^\d(t)=\bar\eta^\d(t)\leq 1-t.$ Therefore, it follows that
 $$\Big|\frac{(\bar P^\d(t) +(1-t))(\bar \eta^\d(t)+(1-t))}{\d+(1-t)^2}\Big|\leq 4.$$
 This says that
 $\{(\bar P^\d +(1-t))(\bar \eta^\d+(1-t))/ [\d+(1-t)^2]:\d>0\}$ is uniformly integrable with limit 1 in $L^1$. Dominant convergence theorem yields that the limit $\bar\eta(\cd)=0$ is the regular solution to
 $$d\bar \eta=-\Big(1-(\bar \eta+(1-t))(1-t)^\dagger \Big)dt,\text{ with }\bar\eta(T)=0.$$
\end{example}

\begin{proposition}
Problem (LQ)$_T $ is closed-loop solvable if and only if Problem (LQ)$_T $ is open-loop solvable and there exists a uniform constant $K$ independent of $s$ such that
\begin{align}\label{uboundu}\dbE_s\int_s^T|\bar u^*(t;s,\xi_1)-\bar u^*(t;s,\xi_2)|^2dt\leq K\dbE_s|\xi_1-\xi_2|^2.\end{align}
Here $\bar u^*(t;s,\xi)$ is the admissible control in \eqref{optiustar} at initial $(s,\xi)$,
\end{proposition}

\begin{proof} The proof for the `only if' part is trivial. We only prove the `if' part. First, we will show that $$\int_0^T|\bar\Th^*(t)|^2dt<\infty.$$
Let $\{e_1,\ldots,e_n\}$  be a set of standard basis vectors of $\mathbb R^n$. Write $\bar X_0^*(\cd;s,e_i)$ be the solution of the homogeneous SDE
$$dX=[AX + B u]dt+[C X  + Du ]dW$$
with
$$\bar X_0^*(s;s,e_i)=e_i\text{ and } u(\cd)=\bar u^*(t;s,e_i)-\bar u^*(t;s,0).$$
Note that $$\bar u^*(\cd;s,e_i)-\bar u^*(\cd;s,0)=\bar \Th^*(\cd)\bar X_0^*(\cd;s,e_i)\in L^2_\dbF(s,T;\dbR^m).$$ By  \eqref{uboundu}, we have
$$\int_s^T|\bar u^*(t;s,e_i)-\bar u^*(t;s,0)|^2dt\leq K.$$

Write
\begin{align*}&\cX(t;s)=(X_0^*(s;s,e_1),\cdots, X_0^*(s;s,e_n)),\\
&\cU(t;s)=(\bar u^*(t;s,e_1)-\bar u^*(t;s,0),\cdots, \bar u^*(t;s,e_n)-\bar u^*(t;s,0)).\end{align*}
Gronwall's inequality yields that
$$\sup_{s\leq t\leq T}|\cX(t;s)|\leq K_1,$$
for some uniform constant $K_1$ independent of $s$. Consequently,
\begin{align*}
\sup_{s\leq r\leq t}|\cX(r;s)-I_n|
\leq
K_1\int_s^t|A(r)|\,dr
+K_2
\left(\int_s^t|B(r)|^2\,dr\right)^{1/2}.
\end{align*}
for some uniform constant $K_2>0.$
Note that $$\int_{t_j}^{t_{j+1}}|\bar \Th^*(t)|^2dt=\int_{t_j}^{t_{j+1}}|\cU(t;s)\cX^{-1}(t;s)|^2dt\leq K_3,$$
for some $K_3>0$ independent of $t_j$. As the partition is finite for any $s\in[0,T)$, we have
$\int_0^T|\bar \Th^*(t)|^2dt<\infty.$
By \eqref{optiustar}, we can conclude that
$\int_0^T|\bar v^*(t)|^2dt<\infty.$
This shows that the admissible closed-loop strategy turns out an $L^2$-closed-loop strategy. Therefore, Problem (LQ)$_T$ is closed-loop solvable. The proof is complete.
\end{proof}

The above proposition indicates
that closed-loop solvability can also be considered as a particular case of open-loop solvability when the $L^2$-norm of the difference of any two optimal controls with least effort (i.e. minimizing $L^2$-norm among all possible optimal controls)    are  bounded by the product of a uniform constant and the square of the $L^2$-norm of the difference of the initial states.

\section{Infinite-Horizon Problems}\label{sec:IP}

It has been proven that open-loop and closed-loop solvability are equivalent in \cite{Sun-Yong-2018}. In this section, we revisit those problems by applying the idea adopted in the previous sections.
Throughout this section, we assume that $A,B,C,D,Q,S,R$ are deterministic constant matrices.

Consider the following $n$-dimensional homogeneous controlled  SDE:
\begin{align}\label{31SDE4-122}\begin{cases}  &dX(t)=[AX(t) + Bu(t) +b(t) ]dt+[CX(t)  + Du(t) +\sigma(t)]dW(t),~t\geq s, \\
 &X(s)=x.\end{cases}\end{align}
The  cost functional is defined by
 \begin{align}\label{31cost4-12}
  & J_\i(s,\xi ;u(\cd)) =\dbE\Big[\int_s^\infty\lan QX(t),X(t)\ran +2\lan SX(t),u(t)\ran+\lan Ru(t),u(t)\ran \\
  &\qq\qq\qq+2\lan q(t),X(t)\ran+2\lan r(t),u(t)\ran dt\Big].\nonumber
\end{align}

For any $u(\cd)\in\sU[0,\infty)$, the solution $X(\cd; s,\xi ;u(\cd))$ to \eqref{31SDE4-122}  belongs to $S^2_\dbF(0,T;\dbR^n)$ for any $T\geq0.$ While this is not sufficient for the well-posedness of the cost functional  due to the lack of integrability over $[0,\infty)$. Therefore, we define the set of {\it admissible controls} by
$$\sU^{ s,\xi }_{ad}[s,\infty):=\Big\{u(\cd)\in\sU[s,\infty)\Big|~\dbE\int_s^\infty|X(t; s,\xi ;u(\cd))|^2dt<\infty\Big\}.$$
Here the superscript $(s,\xi )$ is adopted since this set is initial-data-dependent.

For any $u(\cd)\in\sU^{ s,\xi }_{ad}[s,\infty)$, the cost functional $J_\infty( s,\xi ;u(\cd))$ is well-defined. This
enables us to consider the following optimization problem over $[s,\infty)$:\ms

\noindent {\bf Problem (LQ)$_{\i}$:} for any $( s,\xi )\in\sD $, find a $\bar u(\cd)\in \sU^{ s,\xi }_{ad}[s,\infty)$ such that
\begin{equation*}
J_{\i}( s,\xi ;\bar u(\cd))=\inf_{u(\cd)\in \sU^{ s,\xi }_{ad}[s,\infty)}J_{\i}( s,\xi ; u(\cd))=:V_\i( s,\xi ).
\end{equation*}
Here $V_\i(\cd)$ is called the {\it value function} for Problem (LQ)$_{\i}$. \ms

Problem (LQ)$_{\i}$ is usually referred to as {\it an infinite-horizon homogeneous stochastic LQ control problem.}  Similar as before,  our main effort lies in studying the open-loop solvability and closed-loop solvability, whose definitions will be presented below.

\begin{definition}[Open-Loop Solvability] Problem (LQ)$_{\i}$ is called {\it open-loop solvable   at $( s,\xi )\in\sD$},
if there exists a $\bar u(\cd)\in \sU^{ s,\xi }_{ad}[s,\infty)$ such that
$$V_\i( s,\xi )=J_\i( s,\xi ;\bar u(\cd)).$$
Problem (LQ)$_{\i}$ is called {\it open-loop solvable}  if it is open-loop solvable at all $( s,\xi )\in\sD$.

\end{definition}

To introduce the closed-loop solvability, we need the following definition. Consider the homogeneous system,
\begin{align}\label{31SDE4-122H}\begin{cases}  &dX_0(t)=[AX_0(t) + Bu(t)  ]dt+[CX_0(t)  + Du(t)]dW(t),~t\geq s, \\
 &X_0(s)=x.\end{cases}\end{align}
Such a homogeneous system is denoted by  $[A,C;B,D]$.
 \begin{definition}[Stationary Closed-Loop Strategy and Stabilizer] \rm
 (1). $\Th\in\dbR^{m\times n}$ is called a {\it stationary closed-loop strategy}. Correspondingly, write its realized control using \eqref{31SDE4-122H} by
 $u_0^\Th(\cd)$. Note that $X_0(\cd; s,\xi ;u^{\Th}(\cd))\in S^2_\dbF(s,T;\dbR^n)$ for any $T>0.$

 (2). $\Th\in\dbR^{m\times n}$ is called a {\it stabilizer} for $[A,C;B,D]$ if
$$X_0(\cd; s,\xi ;u_0^\Th(\cd))\in L^2_{\dbF}(s,\infty;\dbR^n)\text{ for each }( s,\xi )\in\sD.$$
Write the set of all stabilizers by $\BS[A,C;B,D]$.
 \end{definition}
 Using the above, we can define the closed-loop solvability.

\begin{definition}[Closed-Loop Solvability]\rm
Problem (LQ)$_{\i}$ is called {\it closed-loop solvable},
if there exists a $\Th\in\BS[A,C;B,D]$ and $v(\cd)\in \sU[s,\infty)$ such that for all  $( s,\xi )\in\sD$,
$$V_\i( s,\xi )=J_\i( s,\xi ; u^{\Th,v}(\cd)).$$
\end{definition}

For the comparison with Problem (LQ)$_T$, we also introduce the  {\it generalized closed-loop solvability.}

\begin{definition}[Generalized Closed-Loop Solvability] \rm
 Problem (LQ)$_{\i}$ is called {\it generalized closed-loop solvable},
if there exists a $\Th\in\dbR^{m\times n}$ and $v(\cd)\in L_\dbF^0(0,\i;\dbR^m)$ such that  at any $( s,\xi )\in\sD$,  there exists an optimal open-loop control $\bar u(\cd)\in \sU_{ad}^{ s,\xi }[s,\infty)$ such that
$$ \bar  u(\cd)=\Th X( s,\xi ;\bar u(\cd))+v(\cd)\text { in }\sU_{ad}^{ s,\xi }[s,\infty).$$

\end{definition}

The idea for the above definition is similar as before: to consider the $L^2$-integrability of control. While the specific structure of the optimal control problems, we can show that those two formulations of closed-loop solvability are equivalent. The following is the result.

\begin{proposition}Problem (LQ)$_{\i}$ is   generalized closed-loop solvable if and only if it is closed-loop solvable.
\end{proposition}
\begin{proof} `if part':
is easily seen
from the definitions.

`only if part': At any $(s,\xi )\in\sD$, suppose $\bar u(\cd)=\Th(\cd) X( s,\xi ;\bar u(\cd))+v(\cd)\in \sU_{ad}^{ s,\xi }[s,\infty)$. For any $T>s,$
$\Th$ is also $L^2$-integrable on $[s,T]$. This yields that
$\bar u(\cd)=u^{\Th,v(\cd)}(\cd)\text{ in }\sU[s,T].$ Since $\bar u(\cd)\in \sU_{ad}^{ s,\xi }[s,\infty)\subseteq \sU[s,\infty)$, so is $u^{\Th,v}(\cd)$. To emphasize the dependence on $(s,\xi )$, we write $u^{\Th,v}(\cd;s,\xi )=u^{\Th,v}(\cd)$.

Note that  \begin{align*}&u_0^{\Th}(\cd;s,\xi -\xi')=u^{\Th,v}(\cd;s,\xi )-u^{\Th,v}(\cd;s,\xi'),\\
&X_0(\cd;s,\xi -\xi';u_0^{\Th}(\cd))=X(\cd;s,\xi ;u^{\Th,v}(\cd))-X(\cd;s,\xi';u^{\Th,v}(\cd))\in L^2_\dbF(s,\i;\dbR^n)\end{align*}
for any $\xi,\xi'\in\dbR^n$.
Therefore, $\Th$ is a stabilizer. The proof is complete.
\end{proof}

The above proposition is not surprising because it has been established that  the closed-loop  and open-loop solvability are equivalent for infinite-horizon problems. While the new framework establish
 a clear
 reason for this: $\Th$, admissible closed-loop strategy on $[0,T]$, is an $L^2$-closed-loop strategy for any $T>0$, since it is
 time invariant.

\section{Concluding Remarks}\label{sec:cr}

Building on \cite{Mei-2026}, this paper demonstrates
the framework of generalized closed-loop solvability for non-homogeneous stochastic LQ control problems over a finite horizon. The equivalence between open-loop and generalized closed-loop solvability has now been established for both finite- and infinite-horizon problems, completing a unified theory of solvability for stochastic LQ control problems. This framework substantially refines the previous formulation of closed-loop solvability by removing the requirement of $L^2$-integrability for closed-loop strategies. For any open-loop solvable problem, the entire time interval $[0,T]$ can be decomposed into at most countably many regions
each of which
is locally closed-loop solvable.

This framework also holds considerable promise for more complex settings, including stochastic LQ problems with switching or random coefficients, as well as stochastic differential games. The authors hope to report further results in these directions in future work.

%
%
%

\appendix

\section{Proof of Theorem \ref{thm1}}\label{appendixa}
\begin{proof}

(1). For any $u(\cd)\in\sU[s,T]$, we have  $u|_{[s,t]}(\cd)\in\sU[t,T]$ and $ u|_{[t,T]}(\cd)\in\sU[t,T].$ Hence
\begin{align*}
&J(s,\xi;u(\cd))=\dbE_s\Big(\int_s^tf(r,X,u)dr+J_T(t,X(t);u|_{[t,T]}(\cd))\Big)\\
&\q\geq \dbE_s\Big(\int_s^tf(r,X,u)dr+V_T(t,X(t))\Big)
\end{align*}
Consequently,
\begin{align*}
&V_T(s,\xi)\geq \essinf_{u(\cd)\in\sU[s,t]}\dbE_s\Big(\int_s^tf(r,X,u)dr+V_T(t,X(t))\Big).
\end{align*}

To prove the reverse inequality, fix a $u(\cd)\in\sU[s,t]$ and write $X(\cd)$ by its corresponding trajectory on $[s,t].$ Consider the following essential infimum:
$$V_T(t,X(t))=\essinf_{v(\cd)\in\sU[t,T]}J_T(t,X(T);v(\cd)).$$
Note that for $v_1(\cd),v_2(\cd)\in\sU[t,T]$, define
\begin{align*}&E=\{J_T(t,X(T);v_1(\cd))\leq J_T(t,X(T);v_2(\cd))\}\in\cF_t\text{ and }v(\cd)=v_1(\cd) I(E)+v_2(\cd)I(E^c).\end{align*}
The uniqueness of the state equation gives that
$$J_T(t,X(T);v(\cd))=J_T(t,X(T);v_1(\cd))\wedge J_T(t,X(T);v_2(\cd)).$$
Therefore there exists a $v_j(\cd)\in\sU[t,T]$ such that
$$J_T(t,X(T);v_j(\cd))\downarrow V_T(t,X(t))=\essinf_{v(\cd)\in\sU[t,T]}J_T(t,X(T);v(\cd)),\text{ a.s.}$$
The following uniform boundedness hold:
$$J_T(t,X(T);v_j(\cd))\leq J_T(t,X(T);0).$$
Otherwise, we may use $v'_j(\cd)$ to replace $v_j$ in the approximating sequence
\begin{align*}v_j'(\cd)=v_j(\cd) I(E_j),~E_j=\{J_T(t,X(T);v_j(\cd))\leq J_T(t,X(T);0)\}\in\cF_t.\end{align*}

Now we can see that
\begin{align*}
&V_T(s,\xi)\leq\dbE_s\Big(\int_s^tf(r,X,u)dr+J(t,X(t);v_j(\cd))\Big).
\end{align*}
Taking $j\rightarrow\infty$, since $\dbE_s J_T(t,X(T);0)<\infty,$ a.s.,  the monotone convergence theorem yields that
\begin{align*}
&V_T(s,\xi)\leq\dbE_s\Big(\int_s^tf(r,X,u)dr+V_T(t,X(t))\Big).
\end{align*}
Taking the essential infimum over $u(\cd)\in\sU[s,t]$, we have
\begin{align*}
&V_T(s,\xi)\leq\essinf_{u(\cd)\in\sU[s,T]}\dbE_s\Big(\int_s^tf(r,X,u)dr+V_T(t,X(t))\Big).
\end{align*}
This completes the proof of Bellman principle.\ss

(2). Due to the linear-quadratic structure,  write the cost functional as
$$
J_T(s,\xi;u(\cd))=J_T^0(s,\xi;u(\cd))+2\cM_s(\xi,u(\cd))+\cN_s,
$$
for some operator $\cM_s$ linear on $\xi$ and $u(\cd)$ and some $\cF_s$-measurable   $\cN_s.$

Since Problem (LQ)$_T$ is open-loop solvable, for every
$(s,\xi)\in\sD$
the functional $J_T(s,\xi;\cdot)$ admits a minimizer on $\sU[s,T]$.
Consequently, its quadratic part must be nonnegative, namely,
\begin{align}\label{J0>0}J_T^0(s,0;\cd)\geq 0\text{ on }\sU[s,T].\end{align}

For $(s,\xi)\in\sD$, let
$\bar u^\xi(\cd)$  be optimal controls of Problem
(LQ)$_T$ corresponding respectively to the initial states $\xi$. Write
$
(\bar X^\xi,\bar Y^\xi,\bar Z^\xi)
$
by  the corresponding optimal state-adjoint triples. By the verification theorem,
\begin{align}\label{optve}\begin{cases}
&d\bar X^\xi
=
[A\bar X^\xi+B\bar u^\xi+b]dt
+[C\bar X^\xi+D\bar u^\xi+\sigma]dW,\\
&d\bar Y^\xi
=
-\big[
A^\top\bar Y^\xi+C^\top\bar Z^\xi
+Q\bar X^\xi+S^\top\bar u^\xi+q
\big]dt
+\bar Z^\xi dW,\\
&\bar X^\xi(s)=\xi,
\qquad
\bar Y^\xi(T)=G\bar X^\xi(T)+g,\\
&B^\top\bar Y^\xi
+D^\top\bar Z^\xi
+S\bar X^\xi
+R\bar u^\xi+r=0,
\qquad
\text{a.s.-}dt\times d\dbP\end{cases}
\end{align}

Set
$$
X_0^\xi=\bar X^\xi-\bar X^0,~u_0^\xi=\bar u^\xi-\bar u^0,~
Y_0^\xi=\bar Y^\xi-\bar Y^0,
~
Z_0^\xi=\bar Z^\xi-\bar Z^0.
$$
Then
\begin{align*}\begin{cases}
&dX_0^\xi
=
(AX_0^\xi +Bu_0^\xi)dt+(CX_0^\xi +Du_0^\xi)dW,\\
&dY_0^\xi
=
-\big(
A^\top Y_0^\xi+C^\top Z_0^\xi
+QX_0^\xi +S^\top u_0^\xi
\big)dt+Z_0^\xi dW,\\
&X_0^\xi (s)=\xi,
\qquad
Y_0^\xi(T)=GX_0^\xi (T),\\
&B^\top Y_0^\xi+D^\top Z_0^\xi+SX_0^\xi +Ru_0^\xi=0.
\end{cases}
\end{align*}
Together with \eqref{J0>0},  the above yields that $u_0^\xi(\cd)\in\sU[s,T]$ is an optimal control for  Problem (LQ)$_T^0$.
Hence Problem (LQ)$_T^0$ is open-loop solvable.

Since Problem (LQ)$_T^0$ is open-loop solvable, by \cite{Mei-2026},
$$
V_T^0(s,\xi)
=
\lan\bar P(s)\xi,\xi\ran$$ with
$
\bar P(s)\geq -K I
$
for a uniform constant $K$.

We next consider the nonhomogeneous value function. Since the state
equation is affine and the cost functional is quadratic, the mapping
$$
\xi\longmapsto
V_T(s,\xi)-V_T(s,0)-V_T^0(t,\xi)
$$
is linear in $\xi$. Indeed, the quadratic part of $V_T(s,\xi)$ is
precisely the value function of the homogeneous problem. Therefore,
for each $s$, there exists an
$\mathcal F_s$-measurable random vector $\bar\eta(t)$ such that
\begin{align}\label{VTVT}
V_T(s,\xi)
=
\lan\bar P(s)\xi,\xi\ran
+
2\lan\bar\eta(s),\xi\ran
+
V_T(s,0).
\end{align}

We now identify $\bar\eta(\cd)$ with the affine part of the adjoint process.
Let $\bar u(\cd)\in\sU[s,T]$ be any optimal control starting from $(s,\xi)$, and let
$(\bar X,\bar Y,\bar Z)$ be the corresponding optimal state-adjoint
triple in \eqref{optimalXYu}. By the Bellman principle, for every
$t\in[s,T]$, the restriction $\bar u|_{[t,T]}$ is optimal for the
problem starting from $(t,\bar X(t))$. The first variation of the
value function with respect to the initial state is therefore given
by the adjoint process:
$
D_\xi V_T(t,\bar X(t))=2\bar Y(t).
$
On the other hand, differentiating \eqref{VTVT} with respect to $\xi$ gives
$$
D_\xi V_T(t,\xi)
=
2\bar P(t)\xi+2\bar\eta(t).
$$
Since $\bar Y\in\sS^2_\dbF(s,T;\mathbb R^n)$, putting $\xi=\bar X(t)$, we get
$$
\bar P\bar X+\bar\eta
=
\bar Y
\in\sS^2_\dbF(s,T;\mathbb R^n).
$$

(3). {\it Sufficiency}. Suppose that \eqref{DRE} admits an
$L^2$-regular solution $P(\cd)$ and \eqref{BSDE1} admits an
$L^2$-regular solution $(\eta(\cd),\zeta(\cd))$. Applying
It\^{o}'s formula to
$
\lan P(t)X(t),X(t)\ran
+
2\lan\eta(t),X(t)\ran
$
and using \eqref{DRE} and \eqref{BSDE1}, we obtain
\begin{align*}
&J_T(s,\xi;u(\cd))=\lan P(s)\xi,\xi\ran+2\lan\eta(s),\xi\ran
+\gamma(s)\\
&\q+
\dbE_s\int_s^T
\lan(R+D^\top P D)^\dagger
(u-\Th X-v),
u-\Th X-v
\ran dt,
\end{align*}
where $\gamma(s)$ is independent of $\xi$ and $u(\cd)$. Since $u^{\Th,v}(\cd)\in\sU[s,T]$ for any $(s,\xi)\in\sD,$ we have $(\Th,v)\in\BU[0,T]$ is optimal.

{\it  Necessity:} Suppose that Problem (LQ)$_T$ is
$L^2$-closed-loop solvable, and let $(\Th,v)$ be an optimal
$L^2$-closed-loop strategy.

Fix two initial states $\xi_1,\xi_2$ and denote the corresponding
closed-loop states by $X_1$ and $X_2$. Their difference
$X^0=X_1-X_2$
satisfies
$$
dX^0=(A+B\Th)X^0dt+(C+D\Th)X^0dW,
\q
X^0(s)=\xi_1-\xi_2.$$
where $u^0(\cd)=u_1(\cd)-u_2(\cd)=\Th(\cd) X^0(\cd).$
This yields that  $\Th(\cd)\in L^2(0,T;\dbR^{m\times n})$ is an optimal closed-loop strategy for Problem (LQ)$_T^0$. By \cite{Mei-2026}, we have
$\Th=
\Th^\circ+\Phi,
$
for some $\Phi\in L^2(0,T;\dbR^{m\times n}$ satisfying
$$
(R+D^\top PD)\Phi=0,\text{ a.s.-}dt.
$$
Moreover, $P(\cd)$ is an
$L^2$-regular solution of \eqref{DRE}.

We now return to the nonhomogeneous terms. For \eqref{optve} with $s=0$, omitting the dependence on $\xi$ below, we have
$Y=PX+\eta.$
Writing
$
Z=P(CX+Du+\sigma)+\zeta
$
and substituting (4.17) into the adjoint equation gives
\begin{align*}
&d\eta
=-\Big[A^\top\eta+C^\top\zeta+Pb+C^\top P\sigma+q
+\Theta^\circ\big(B^\top\eta+D^\top\zeta+D^\top P\sigma+r\big)\Big]dt
+\zeta dW,
\end{align*}
with
$
\eta(T)=g.
$
This is precisely BSDE \eqref{BSDE1}.

The stationarity condition becomes
$$
(R+D^\top PD)v+B^\top\eta+D^\top\zeta+D^\top P\sigma+r=0,\text{ a.s.-}dt\times d\dbP.
$$
Consequently,
$
B^\top\eta+D^\top\zeta+D^\top P\sigma+r\in\Im[R+D^\top PD]$ and
$$
v(\cd)=v^\circ(\cd)+\phi(\cd)$$
for some $\phi(\cd)\in L^2_\dbF(0,T;\dbR^m)$ satisfying
$$
(R+D^\top PD)\phi=0,\text{ a.s.-}dt.
$$

Since $v(\cd)\in L^2_\dbF(0,T;\dbR^m)$, this also implies the
$L^2$-regularity of the BSDE solution. Therefore \eqref{DRE}
admits an $L^2$-regular solution and \eqref{BSDE1} admits an
$L^2$-regular solution.
\ss

(3). Suppose that the uniform convexity condition holds. Namely, there
exists $\lambda>0$ such that
$$
J_T^0(0,0;u(\cd))\geq\lambda\dbE\int_0^T|u(t)|^2dt,
\q u\in\sU[0,T].
$$
The standard Riccati characterization of uniform convexity implies
that DRE \eqref{DRE} admits a strongly regular solution $P$.
In particular, there exists $\lambda_0>0$ such that
$$
R+D^\top PD\geq\lambda_0 I,
\q
\text{a.e. on }[0,T].
$$
Then the $L^2$-wellposedness of the DRE and BSDE holds naturally from (3). The proof is complete.
\end{proof}
\end{document}